\documentclass[11pt]{amsart}
\usepackage{amscd, amssymb, pgf, tikz, hyperref, tikz-cd}
\usepackage{newtxtext}
\usepackage{newtxmath}

\newcommand{\field}[1]{\mathbb{#1}}

\newcommand{\NN}{\field{N}}

\newcommand{\ZZ}{\field{Z}}

\newcommand{\Aa}{\mathcal{A}}
\newcommand{\Bb}{\mathcal{B}}
\newcommand{\Cc}{\mathcal{C}}

\newcommand{\Ff}{\mathcal{F}}
\newcommand{\Gg}{\mathcal{G}}

\newcommand{\Mm}{\mathcal{M}}
\newcommand{\Nn}{\mathcal{N}}

\newcommand{\Ii}{\mathcal{I}}

\newcommand{\la}{\langle}
\newcommand{\ra}{\rangle}

\newcommand{\ds}{\displaystyle}

\newcommand{\go}{\Gg^{(0)}}
\newcommand{\Bis}{\operatorname{Bis}}

\newtheorem{thm}{Theorem}[section]
\newtheorem{cor}[thm]{Corollary}
\newtheorem{lem}[thm]{Lemma}
\newtheorem{prop}[thm]{Proposition}

\theoremstyle{definition}
\newtheorem{dfn}[thm]{Definition}

\theoremstyle{remark}
\newtheorem{rmk}[thm]{Remark}

\newtheorem{example}[thm]{Example}

\newtheorem*{examples*}{Examples}

\numberwithin{equation}{section}

\title{ Relative homology and cohomology of ample groupoids }

\author{Valentin Deaconu}
\address{Valentin Deaconu \\ Department of Mathematics (084)\\ University
of Nevada\\ Reno NV 89557-0084\\ USA} \email{vdeaconu@unr.edu}
\author{Marius Ionescu}
\address{ Marius Ionescu\\ United States Naval Academy\\ Annapolis\\ MD 21402-5002\\ USA}
\email{ionescu@usna.edu}



\thanks{The views expressed in this paper are those of the authors 
and do not reflect the official policy or position of the U.S. Naval
Academy, Department of the Navy, the Department of Defense, or the
U.S. 
Government.}

\begin{document}
\begin{abstract}
We use modules $M$ and homological algebra to define the relative homology $H_*(\Gg,\Gg';M)$ and relative cohomology $H^*(\Gg,\Gg';M)$ for ample groupoids $\Gg, \Gg'$ when $\Gg'$ is a subgroupoid of $\Gg$ with the same unit space, or a quotient of $\Gg$ with special properties. We prove exact sequences relating $H_*(\Gg,\Gg';M)$ and $H^*(\Gg,\Gg';M)$ to the homology and cohomology of $\Gg$ and $\Gg'$. For $\Gg'\subseteq \Gg$ clopen we prove that $H^*(\Gg,\Gg';M)$ is isomorphic to the relative sheaf cohomology $H^*_c(\Gg, \Gg';\Mm)$, defined using cocycles vanishing on $\Gg'$. We consider some examples related to subshifts of finite type and to action groupoids.

\end{abstract}

\maketitle

\section{Introduction}
\bigskip 
The cohomology of \'etale groupoids was first defined by Haefliger in Chapter III of \cite{H76}, using a complex of non homogeneous cochains with values in a sheaf.  In his thesis \cite{R80}, Renault defines the cohomology of a topological groupoid by using (normalized) continuous cocycles with values in a locally compact group bundle.  To define cohomology groups in connection with elementary $C^*$-bundles, Kumjian  was using sheaves and derived functors of the invariant section functor, see \cite{K88}. For a review of some of these definitions and the connection with the cohomology of small categories, see \cite{GK}. In \cite{T06},  Tu showed  that Haefliger's cohomology for \'etale groupoids, Moore's cohomology for locally compact groups and the Brauer group of a locally compact groupoid are particular cases of sheaf cohomology for topological simplicial spaces.
Recently, there has been significant progress in understanding the homology of ample groupoids $\Gg$ and their relationship with the $K$-theory of their $C^*$-algebra $C_r^*(\Gg)$, see for example \cite{M12, FKPS, BDGW, PY22}. There are connections with the dynamic asymptotic dimension of an \'etale groupoid and, using the unstable equivalence relation of a Smale space, with the homology of hyperbolic dynamical systems defined by I. Putnam, see \cite {PY23}. One key ingredient for ample groupoids is the fact that the category of $\Gg$-sheaves is equivalent to the category of $\Gg$-modules, see \cite{S14}. In  \cite{Li25}, X. Li constructed a spectrum whose homology groups recover groupoid homology, and proved the  $AH$ conjecture of Matui, in connection with the topological full group. 

Many of these results are proven for not necessarily Hausdorff
groupoids. In this paper, all spaces and all groupoids that we
consider are Hausdorff, with the exception of the total space of a sheaf. To make use of a certain projective resolution, we must assume that the unit space of $\Gg$ is $\sigma$-compact. This is true for locally compact groupoids that are second countable.

Our motivation for studying relative homology and relative cohomology for ample groupoids  comes from  Matui's work  \cite{Ma22} and from the paper of Ribes \cite{R69}.   Matui defined relative homology for ample groupoids and proved the existence of certain long exact sequences, illustrated with several examples, see \cite{Ma22}. His inspiration came from Putnam's work on relative $K$-theory.

We recall that, given a $C^*$-algebra $B$ and a subalgebra $B'$, Karoubi defined relative $K$-theory $K_i(B', B)$ for $C^*$-algebras, see \cite{Ka78, P21, Ha21}.  
There is a six-term exact sequence
\[K_0(B', B)\stackrel{\nu}{\longrightarrow} K_0(B')\stackrel{i_*}{\longrightarrow} K_0(B)\]\[\uparrow\hspace{40mm}\downarrow\]\[K_1(B)\stackrel{i_*}{\longleftarrow}K_1(B')\stackrel{\nu}{\longleftarrow}K_1(B',B),\]
where $i$ is the inclusion map. If $B'$ is a closed two-sided ideal, then \[K_i(B', B)\cong K_{i+1}(B/B').\]
This relative $K$-theory is applied by Putnam in \cite{P21} to groupoid $C^*$-algebras, in the so-called subgroupoid situation and factor groupoid situation.

Matui assumed first that $\Gg'$ is an open subgroupoid of an ample groupoid $\Gg$ with the same unit space and that the inclusion $\Gg'\subseteq \Gg$ is regular. This means that the map $r:\Gg\setminus \Gg'\to r(\Gg\setminus \Gg')$ is open, when the image is given the quotient topology. For $A$ a discrete abelian group, the chain complex $\Cc(\Gg', A)=(C_c(\Gg'^{(n)},A))_n$ is naturally identified with a subcomplex of $\Cc(\Gg, A)=(C_c(\Gg^{(n)},A))_n$ and there is an exact sequence
\[0\to \Cc(\Gg',A)\to \Cc(\Gg,A)\to \Cc(\Gg,A)/\Cc(\Gg',A)\to 0.\]
 In \cite{Ma22},  the relative homology, denoted   $H_*(\Gg/\Gg',A)$, is defined to be the homology groups of the chain complex $\Cc(\Gg,A)/\Cc(\Gg',A)=(C_c(\Gg^{(n)}\setminus \Gg'^{(n)},A))_n$ and it is proven that there is a long exact sequence
\[\dots\to H_n(\Gg', A)\to H_n(\Gg,A)\to H_n(\Gg/\Gg',A)\to H_{n-1}(\Gg', A)\to \cdots\]
Note that $\Gg/\Gg'$ is just a notation and it is not  a quotient groupoid. 

Matui considers also a regular homomorphism $\pi:\Gg\to \Gg'$  between ample
groupoids. This means that $\pi$ is continuous, surjective, proper  and for all $x\in \Gg^{(0)}$, $\pi$ induces a bijection from $r^{-1}(x)$ to $r^{-1}(\pi(x))$. For $A$ a discrete abelian group, it is proven  that there is an exact sequence of chain complexes
\[0\to \Cc(\Gg',A)\stackrel{\pi^*}{\longrightarrow}\Cc(\Gg, A)\to \Cc(\Gg,A)/\Cc(\Gg',A)\to 0\]
and a long exact sequence
\[\cdots\to H_n(\Gg', A)\stackrel{H_n(\pi^*)}{\longrightarrow} H_n(\Gg, A)\to H_n(\Gg/\Gg',A)\to H_{n-1}(\Gg', A)\to\cdots\]
where the relative groups are again the homology groups of the chain complex $\Cc(\Gg,A)/\Cc(\Gg',A)$.

We are generalizing Matui's results about relative homology and Ribes' results about relative cohomology of discrete groups, using definitions from \cite{DI}. We now describe the content of this article.  In section 2, we recall the definition of homology for ample groupoids $\Gg$ using $\Gg$-modules and homological algebra.

For an open subgroupoid $\Gg'$ of  $\Gg$ with the same unit space, in section 3 we define the relative homology $H_*(\Gg, \Gg';M)$ with values in a $\Gg$-module $M$ using a chain complex $\ZZ[\Gg^{(*)}]\otimes_\Gg N$, where $N$ is the kernel of the surjective homomorphism $\ZZ[\Gg]\otimes_{\Gg'}M\to M$ given by $f\otimes m\mapsto fm$. Recall that $C_c(X,\ZZ)$ is denoted by $\ZZ[X]$. We prove the existence of a long exact sequence 
 \[\cdots \rightarrow H_n(\Gg', M)\rightarrow H_n(\Gg, M) \rightarrow H_n(\Gg, \Gg';M) \rightarrow H_{n-1}(\Gg', M) \rightarrow \cdots \]
 In the particular case when $M=\ZZ[\Gg^{(0)}]$, we recover Matui's relative homology $H_*(\Gg/\Gg',\ZZ)$.
 A similar exact sequence is obtained in the factor groupoid situation with $\pi:\Gg\to \Gg'$ an \'etale, proper surjective homomorphism taking $r^{-1}(x)$ to $r^{-1}(\pi(x))$,
 \[\dots\to H_n(\Gg', M)\to H_n(\Gg,\pi^*M)\to H_n(\Gg ,\Gg'; M)\to H_{n-1}(\Gg, \pi^*M)\to  \cdots\]

In section 4, we recall the definition of cohomology for ample groupoids $\Gg$  and the cocycle cohomology with values in a $\Gg$-sheaf from \cite{DI}.  If $\Gg'\subseteq \Gg$ is a clopen subgroupoid with the same unit space  and  $M$ is a $\Gg$-module, we use the co-induced $\ZZ[\Gg]$-module
$M^*=\ZZ[\Gg]\text{Hom}_{\Gg^\prime}(\ZZ[\Gg],M)$ and the cokernel $L$ of the injective map $\gamma:M\to M^*, \gamma(m)(f)=fm$ to define $H^n(\Gg ,\Gg' ;M)$ and to get a long exact sequence 
\[\dots\to H^n(\Gg,M)\to H^n(\Gg', M)\to H^n(\Gg ,\Gg' ;M)\to H^{n+1}(\Gg, M)\to \cdots\]
 A similar exact sequence is obtained in the factor groupoid situation with $\pi:\Gg\to \Gg'$ an \'etale, proper surjective homomorphism such that all $\pi^{(n)}:\Gg^{(n)}\to \Gg'^{(n)}$ are surjective,
 \[\dots\to H^n(\Gg',M)\to H^n(\Gg, \pi^*M)\to H^n(\Gg ,\Gg'; M)\to H^{n+1}(\Gg', M)\to \cdots\]

In section 5, for $\Gg'\subseteq \Gg$ clopen we define the relative sheaf cohomology $H^*_c(\Gg, \Gg';\Mm)$ using cochains vanishing on $\Gg'$ and we prove that $H^*(\Gg,\Gg';M)$ is isomorphic to $H^*_c(\Gg, \Gg';\Mm)$.

In  section 6, we consider some examples related to subshifts of finite type and action groupoids. Particular cases include the Cuntz groupoid $\Gg_p$ with its $UHF$ subgroupoid $\Ff_p$ and the action groupoid $\Gg=\ZZ\ltimes X$ for $X$ the Cantor set, 
with the subgroupoid $\Gg_{y}$ obtained by breaking the orbit of $y\in X$.  

Auxiliary results needed in the paper about co-effaceable functors and projective modules  are included  in an appendix, which also contains a detailed description of the cohomology group $H^1(\Gg_A,\ZZ)$ for $\Gg_A$ defined by  a subshift of finite type.

\bigskip
 
 {\bf Acknowledgement}. We thank Alex Kumjian for helpful discussions.

\bigskip

\section{Homology  of ample groupoids and $\Gg$-modules}
\bigskip

In this section, we review the definition of homology of an ample groupoid $\Gg$ and of the concept of $\Gg$-module. We first recall the definition of homology  $H_*(\Gg, A)$ with coefficients in an abelian group $A$, which was introduced  in \cite{CM} in a more general framework,  and studied in \cite{M12} for the case of ample groupoids. Recall that  an ample groupoid $\Gg$ is an \'etale  groupoid such that its unit space 
$\Gg^{(0)}$ is totally disconnected. Then we switch to $H_*(\Gg, M)$ for $\Gg$-modules $M$ and give the homological algebra definition using  resolutions and the \text{Tor} bifunctor.

 Let $A$ be a topological abelian group and
let $\pi: X \to Y$ be a local homeomorphism between two locally compact Hausdorff spaces. Denote by $C_c(X, A)$ the abelian group of continuous compactly supported functions with pointwise addition. Given $f\in C_c(X, A)$, define a map
\begin{equation}
  \label{eq:pi_star} 
  \pi_*:C_c(X,A)\to C_c(Y,A),\;\; \pi_*(f)(y):= \sum_{\pi(x)=y} f(x),
\end{equation}
which is a group homomorphism.

For  an \'etale groupoid $\Gg$, let $\Gg^{(1)}=\Gg$ and for $n\ge 2$, let $\Gg^{(n)}$ be the space of composable strings $(g_1,g_2,...,g_n)$
of $n$ elements in $\Gg$, with the product topology. For $n\ge 2$ and  $ i = 0,...,n$, we let $\partial^n_i : \Gg^{(n)} \to \Gg^{(n-1)}$ be the face maps defined by

\[\partial^n_i(g_1,g_2,...,g_n)=\begin{cases}(g_2,g_3,...,g_n)&\;\text{if}\; i=0,\\
 (g_1,...,g_ig_{i+1},...,g_n) &\;\text{if} \;1\le i\le n-1\\
(g_1,g_2,...,g_{n-1})& \;\text{if}\; i = n.\end{cases},\]
which are local homeomorphisms.
Consider the homomorphisms of abelian groups $d_n : C_c(\Gg^{(n)}, A) \to C_c(\Gg^{(n-1)}, A)$ given by 
\begin{equation}
\label {diff}
d_1=s_*-r_*,\;\; d_n=\sum_{i=0}^n(-1)^i\partial^n_{i*}\; \text{for}\; n\ge 2.
\end{equation}
Recall that $s,r: \Gg\to \Gg^{(0)}$ are the source and the range maps and \[\partial^n_{i*}: C_c(\Gg^{(n)},A)\to C_c(\Gg^{(n-1)},A), \]\[ \partial^n_{i*}(f)(g_1,...,g_{n-1})=\sum_{\partial^n_i(h_1,h_2,...,h_n)=(g_1,...,g_{n-1})}f(h_1,h_2,...,h_n).\]
It can be verified that the differentials $d_n$ satisfy $d_n\circ d_{n+1}=0$ for all $n\ge 1$.
\begin{dfn}
The homology groups $H_n(\Gg, A)$ are by definition  the homology groups of the chain complex $C_c(\Gg^{(*)},A)$ given by
\[
0\stackrel{d_0}{\longleftarrow} C_c(\Gg^{(0)},A)\stackrel{d_1}{\longleftarrow}C_c(\Gg^{(1)},A)\stackrel{d_2}{\longleftarrow}C_c(\Gg^{(2)},A)\longleftarrow\cdots,\]
i.e. $H_n(\Gg,A)=\ker d_n/\text{im } d_{n+1}$. We write $H_n(\Gg)$ for $H_n(\Gg,\ZZ)$.
\end{dfn}


It is known that two Morita equivalent \'etale groupoids have the same homology. For different kinds of equivalence of groupoids, including Kakutani equivalence and similarity of groupoids, see section 3 in \cite{FKPS}. In particular, the homology of a proper principal groupoid is isomorphic to the homology of the orbit space. 

An \'etale  groupoid homomorphism $\phi:\Gg_1\to \Gg_2$ induces local homeomorphisms 
\[\phi^{(n)}:\Gg_1^{(n)}\to \Gg_2^{(n)},\;\; \phi^{(n)}(g_1,...,g_n)=(\phi(g_1),...,\phi(g_n))\] and maps $\phi_*^{(n)}:C_c(\Gg_1^{(n)},A)\to C_c(\Gg_2^{(n)},A)$, 
\begin{equation}
\label{eq phi}
\phi_*^{(n)}(f)(h_1,...,h_n)=\sum_{\phi^{(n)}(g_1,...,g_n)=(h_1,..., h_n)}f(g_1,..., g_n)
\end{equation}
for $(g_1,...,g_n)\in \Gg_1^{(n)}$ and $(h_1,...,h_n)\in \Gg_2^{(n)}$, which commute with the differentials. Therefore, the homomorphism $\phi$ induces  homology group homomorphisms, denoted $\phi_*:H_*(\Gg_1,A)\to H_*(\Gg_2,A)$, and $\phi\mapsto \phi_*$ preserves composition.  As a consequence, if $\{\Gg_i\}_{i\ge 0}$ is an increasing sequence of open subgroupoids of $\Gg$ such that $\ds \Gg=\bigcup_{i=0}^\infty \Gg_i$, then $H_*(\Gg,A)\cong \varinjlim H_*(\Gg_i,A)$. For example, the homology of an $AF$-groupoid can be computed using inductive limits.

We write $\Bis(\Gg)$ for the set
of compact open bisections of an ample groupoid. 
Since an ample (Hausdorff) groupoid has  a basis of
compact open bisections,  the abelian group $C_c(\Gg,\ZZ)$ consists of
locally constant functions with compact open support. It is generated
by the indicator functions $\chi_U$ of compact open bisections. In
\cite{BDGW}, \cite{M25} and in other papers, $C_c(\Gg,\ZZ)$ is denoted by
$\ZZ[\Gg]$  and it has a ring structure with multiplication given by
convolution: for $f_1,f_2\in \ZZ[\Gg]$, 
\[(f_1 f_2)(g)=\sum_{h\in \Gg_{r(g)}}f_1(h^{-1})f_2(hg),\] where $\Gg_u=\{g\in \Gg: s(g)=u\}$. This ring has local units, in the sense that for any finite collection $f_1,...,f_n$ of elements in $\ZZ[\Gg]$, there is an idempotent $e\in \ZZ[\Gg]$ such that $e f_i=f_i e=f_i$ for each $i=1,...,n$. One can take $e=\chi_U$ for a certain compact open set $U\subseteq \Gg^{(0)}$. 

\begin{dfn}For $\Gg$ an ample groupoid, a $\Gg$-module is a (left) $\ZZ[\Gg]$-module $M$ (assumed non-degenerate or unitary in the sense that $\ZZ[\Gg]M=M$). 
\end{dfn}

The  locally compact Hausdorff spaces $X$ on which $\Gg$ acts (on the left) such that the anchor map $p:X\to \Gg^{(0)}$ is a surjective local homeomorphism provide important examples of $\Gg$-modules $M=\ZZ[X]$, with the left action given by
\[(f\cdot m)(x)=\sum_{g\in \Gg_{p(x)}}f(g^{-1})m(g\cdot x)\] for $f\in \ZZ[\Gg]$ and $m\in \ZZ[X]=C_c(X,\ZZ)$. Note that $X$ is also totally disconnected.

We recall the following construction and lemma from \cite{DI}, which will be used in the proof of Theorem \ref{thm:cont_cocycle}. Let $X$ be a
left $\Gg$-space such that the anchor map $p$ is a local 
homeomorphism. For $x\in X$ and $V$  a compact open subset of
$X$ such that $x\in V$ and $p|_V:V\to p(V)$ is a homeomorphism, we
define the element $\langle x\rangle_V\in C_c(X,\ZZ)$ to be the
indicator function of $V$:
\begin{equation}
  \label{eq:x_V}
  \langle  x \rangle_V(y)=\chi_V(y)=
  \begin{cases}
    1 & \text{ if }y\in V\\
    0 & \text{ otherwise.}
  \end{cases}
\end{equation}
Note that $\la x\ra_V(x)=1$.

\begin{lem}\label{lem:section_xV}
  Assume that $X$ is a left $\Gg$-space such that the anchor map $p$ is a local 
homeomorphism. Let $x\in X$ and let $V$ be as in the paragraph preceding this
lemma. Let $g\in \Gg$ such that $s(g)=p(x)$ and let $U\in \Bis(\Gg)$
such that $g\in U$. Then
\begin{equation}
  \label{eq:g_x_V}
  \chi_U\cdot \langle x \rangle_V=\langle  g\cdot x \rangle_{UV},
\end{equation}
where $UV=\{h\cdot y\,:\,h\in U,y\in V,s(h)=p(y)\}$.
\end{lem}

Since $\Gg$ acts on the left on $\Gg^{(n)}$ using the anchor map \[p:
  \Gg^{(n)}\to \Gg^{(0)}, \;\;p(g_1, g_2,...,g_n)=r(g_1)\] such
that  \[g\cdot(g_1,g_2,...,g_n)=(gg_1,g_2,...,g_n)\] for
$s(g)=r(g_1)$, 
the abelian groups $\ZZ[\Gg^{(n)}]$ become  $\Gg$-modules in a natural way.

To define the homology $H_*(\Gg, M)$ of an ample groupoid with values in a $\Gg$-module $M$, Miller (see Example 2.14 in \cite{M25} or Chapter 4 in \cite{M22})  is using a flat resolution of the $\Gg$-module $\ZZ[\Gg^{(0)}]$, called the bar resolution:
\begin{equation}\label{bar}
\cdots\stackrel{b_{n+1}}{\longrightarrow}\ZZ[\Gg^{(n+1)}]\stackrel{b_n}{\longrightarrow}\ZZ[\Gg^{(n)}]\stackrel{b_{n-1}}{\longrightarrow}\cdots\stackrel{b_1}{\longrightarrow} \ZZ[\Gg^{(1)}]\stackrel{b_0}{\longrightarrow}\ZZ[\Gg^{(0)}]\to 0.
\end{equation}
 The maps $b_n$ are defined as follows. For $n\ge 1$ and $0\le i\le n$, let $b_i^n:\Gg^{(n+1)}\to \Gg^{(n)}$ be such that
\[b_i^n(g_0,...,g_n)=\begin{cases}(g_0,...,g_ig_{i+1},...,g_n)&\;\text{if}\; i<n,\\
 (g_0,...,g_{n-1})& \;\text{if}\; i = n.\end{cases}\]
 The maps $b_i^n$ are $\Gg$-equivariant local homeomorphisms and induce $\Gg$-module maps $b^n_{i*}:\ZZ[\Gg^{(n+1)}]\to \ZZ[\Gg^{(n)}]$. Then  $b_n:\ZZ[\Gg^{(n+1)}]\to \ZZ[\Gg^{(n)}]$ for $n\ge 1$ are given by 
\begin{equation}\label {bardiff}
b_n=\sum_{i=0}^n(-1)^ib^n_{i*}
\end{equation}
and let $b_0=r_*:\ZZ[\Gg^{(1)}]\to\ZZ[\Gg^{(0)}]$.
 
The exactness of the bar resolution \eqref{bar} is witnessed by a chain homotopy $h_{n*}:\ZZ[\Gg^{(n)}]\to \ZZ[\Gg^{(n+1)}]$ induced by the local homeomorphisms
  \[h_n:\Gg^{(n)}\to \Gg^{(n+1)},\; h_n(g_0,...,g_{n-1})=(r(g_0),g_0,...,g_{n-1})\;\text{for}\; n\ge 1,\]
  with $h_0:\Gg^{(0)}\to \Gg$ being the inclusion. 
  Indeed, it can be proved that $\ker b_{n-1}=\text{Im } b_n$ since for $n\ge 1$ we have $b_{n-1}\circ b_n=0$ and $b_n\circ h_{n*}+h_{(n-1)*}\circ b_{n-1}=id$. Also $b_0\circ h_{0*}=id$.
 
\begin{rmk}
Note that there is a typo in Example 2.14 of \cite{M25}, where $b_0$ is defined
to be $s_*$ instead of $r_*$. This typo was carried over into \cite{DI}.
However, that typo does not affect the definitions and results in either of
these papers once we make the correction. For example, we check that $b_0\circ
b_1=0$ as well as $b_1\circ h_{1*}+h_{0* }\circ b_0=id$. We have
\[(b_0f)(x)=\sum_{r(g)=x}f(g),\;\text{ and }\,
(b_1f)(g)=\sum_{r(g_0)=r(g)}f(g_0, g_0^{-1}g)-\sum _{r(g_1)=s(g)}f(g,g_1),\]
Hence
\begin{multline*}
(b_0\circ
    b_1)(f)(x)=\sum_{r(g)=x}b_1(f)(g)\\=\sum_{r(g)=x}\left(\sum_{r(g_0)=r(g)}f(g_0,g_0^{-1}g)
    -\sum_{r(g_1)=s(g)} f(g,g_1) \right)\\
    =\sum_{r(g_0)=x}\sum_{r(g)=x}f(g_0,g_0^{-1}g)-\sum_{r(g)=x}\sum_{r(g_1)=s(g)}f(g,g_1)=0.
\end{multline*}
Also
  \[(h_{0*}f)(g)=\begin{cases} f(x) \; \text{if} \; g=x\in \Gg^{(0)} \\ 0\;\text{if}\; g\neq x,\end{cases}\]
  and
\[(h_{1*}f)(g_0,g_1)=\begin{cases} f(g_1)\;\text{if}\; g_0=r(g_1)\\ 0\;\text{if}\; g_0\neq r(g_1),\end{cases}\]
therefore
\[
    (b_1\circ h_{1*})(f)(g)=\begin{cases}
    f(g)-\ds\sum_{r(g_1)=g}f(g_1)\;\text{ if }\;g\in \go\\
        f(g)\; \text{ otherwise,}
\end{cases}
\]
while 
\[
    (h_{0*}\circ b_0)(f)(g)=\begin{cases}
   \ds \sum_{r(g_1)=g}f(g_1)\;\text{ if }\;g\in \go\\
        0\;\text{ otherwise.}
\end{cases} 
\]
Hence $(b_1\circ h_{1*})(f)(g)+(h_{0*}\circ b_0)(f)(g)=f(g)$ for all $g\in \Gg$.
\end{rmk}
  
  For ample groupoids with $\sigma$-compact unit space, since the groupoid ring $\ZZ[\Gg]$ has enough idempotents, the above bar resolution is projective, see section 2.3 in \cite{BDGW}. This condition is satisfied by many groupoids; in particular, in all our examples, the unit spaces are compact.
  
 The set of coinvariants $M_\Gg$ of a $\Gg$-module $M$ is by definition the abelian group $\ZZ[\Gg^{(0)}]\otimes_\Gg M$. We may think of $M_\Gg$ as a quotient of $M$ via the surjective map $M\to M_\Gg, m\mapsto e\otimes m$ for an idempotent $e\in \ZZ[\Gg^{(0)}]$ such that $e\cdot m=m$.
 
 The coinvariants of the $\Gg$-module $\ZZ[\Gg^{(n+1)}]$ for $n\ge 1$ is isomorphic to $\ZZ[\Gg^{(n)}]$. 
 Taking the coinvariants of the above bar resolution, one obtains the new chain complex
  \[\cdots\stackrel{(b_{n+1})_{\Gg}}{\longrightarrow}\ZZ[\Gg^{(n)}]\stackrel{(b_n)_{\Gg}}{\longrightarrow}\ZZ[\Gg^{(n-1)}]\longrightarrow\cdots\stackrel{(b_2)_{\Gg}}{\longrightarrow} \ZZ[\Gg^{(1)}]\stackrel{(b_1)_{\Gg}}{\longrightarrow}\ZZ[\Gg^{(0)}]\to 0,\]
  where $(b_n)_{\Gg}$ are in fact the differentials $d_n$ as in \eqref{diff} defined using the face maps $\partial^n_i:\Gg^{(n)}\to \Gg^{(n-1)}$ for $n\ge 2$. The homology of this new chain complex computes $H_*(\Gg,\ZZ)\cong\text{Tor}^{\Gg}_*(\ZZ[\Gg^{(0)}], \ZZ[\Gg^{(0)}])$.  
 \begin{dfn} 
  By tensoring the bar resolution  \eqref{bar} with $M$ we get a new chain complex which computes \[H_*(\Gg, M)\cong\text{Tor}^{\Gg}_*(\ZZ[\Gg^{(0)}],M),\] see Definition 2.13 in \cite{M25}.
\end{dfn}

Note that $H_0(\Gg,M)\cong M_{\Gg}$, the set of coinvariants. If $\phi:\Gg_1\to \Gg_2$ is an \'etale homomorphism and $M$ is a $\Gg_2$-module, then there is a group homomorphism $\phi_*:H_*(\Gg_1,\phi^*M)\to H_*(\Gg_2, M)$, where $\phi^*M$ is the pullback $\Gg_1$-module.

\bigskip

\section{Relative homology}

\bigskip
Let $\Gg$ be an ample groupoid  and let $\Gg'\subseteq \Gg$ be an open subgroupoid with the same unit space. We have $\ZZ[\Gg']\subseteq \ZZ[\Gg]$, and  it follows
that $\ZZ[\Gg]$ becomes a $\Gg'$-module.
For $M$ a $\Gg'$-module, the induced $\Gg$-module is \[\text{Ind}_{\Gg'}^\Gg M=\ZZ[\Gg]\otimes_{\Gg'}M.\] 

\begin{rmk}
There is an isomorphism 
\[\text{Hom}_{\Gg}(\ZZ[\Gg^{(n)}],\text{Ind}_{\Gg'}^\Gg M)\cong \text{Hom}_{\Gg'}(\ZZ[\Gg'^{(n)}],M)\]
and we have $H_*(\Gg, \text{Ind}_{\Gg'}^\Gg M)\cong H_*(\Gg', M)$ (Shapiro's Lemma, see Lemma 2.19 in \cite{M25}). For the case of groups, this is part of Proposition 6.2 in \cite{Br}.
\end{rmk}
\begin{lem}\label{es1}
For an ample groupoid $\Gg$ with $\sigma$-compact unit space and any exact sequence $0\to M'\to M\to M''\to 0$ of $\Gg$-modules there is a natural map $\partial_n:H_n(\Gg,M'')\to H_{n-1}(\Gg, M')$ such that the sequence
    \[0\leftarrow H_0(\Gg,M'')\leftarrow H_0(\Gg,M)\leftarrow H_0(\Gg,M')\stackrel{\partial_1}{\leftarrow} H_1(\Gg,M'')\leftarrow H_1(\Gg,M)\leftarrow\cdots\]
is exact.

\end{lem} 

\begin{proof}
Using the bar resolution  \eqref{bar} which is projective, this follows from the  exact sequence of chain complexes
\[0\to \ZZ[\Gg^{(*)}]\otimes_\Gg M'\to \ZZ[\Gg^{(*)}]\otimes_\Gg M\to \ZZ[\Gg^{(*)}]\otimes_\Gg M''\to 0\]
and Theorem 1.3.1 in \cite{W}.
\end{proof}
Given a $\Gg$-module $M$, there is a surjective homomorphism $\ZZ[\Gg]\otimes_{\Gg'}M\to M$ given by $f\otimes m\mapsto fm$. Denote by
$N$ its kernel. We have an exact sequence of $\Gg$-modules
\[0\to N\to \ZZ[\Gg]\otimes_{\Gg'}M\to M\to 0.\]

\begin{dfn}
Given an ample groupoid $\Gg$ with $\sigma$-compact unit space and $\Gg'\subseteq \Gg$ an open subgroupoid with the same unit space, we define the relative homology $H_*(\Gg,\Gg^\prime;M)$ with coefficients in the $\Gg$-module $M$ to be the
(shifted) homology of the chain complex $\ZZ[\Gg^{(*)}]\otimes _\Gg N$ with the maps
induced from $d_n$.
\end{dfn}

 \begin{thm}\label{LES} Let $\Gg$ be ample with $\sigma$-compact unit space, and let $\Gg'\subseteq \Gg$ be an open subgroupoid with the same unit space. Using Lemma \ref{es1} , for $M$ a $\Gg$-module, we get a long exact sequence 
  \[ 0\leftarrow H_0(\Gg, M)\leftarrow H_0(\Gg, \text{Ind}_{\Gg'}^ {\;\Gg}(M))\leftarrow H_0(\Gg, N)\leftarrow H_1(\Gg, M)\to\cdots\]
  which gives the long exact sequence 
  \[0\leftarrow H_0(\Gg,M)\leftarrow H_0(\Gg', M)\leftarrow H_1(\Gg, \Gg';M)\leftarrow H_1(\Gg, M)\leftarrow \cdots\]
  \end{thm}
  
   \begin{cor}
    If $\Gg^\prime=\go$, then $H_n(\Gg,\go; M)\cong H_n(\Gg, M)$ for all $n\ge 2$.
\end{cor}
\begin{proof}
The same proof as in Example 5.1 of \cite{DI} shows that $H_n(\go,M)=0$ for all
$n\ge 1$. The conclusion follows from Theorem \ref{LES}.
\end{proof}

  \begin{rmk}
  If $M=\ZZ[\Gg^{(0)}]$, the kernel of the map $\ZZ[\Gg]\otimes_{\Gg'}\ZZ[\Gg^{(0)}]\to \ZZ[\Gg^{(0)}]$ given by $f\otimes m\mapsto fm$ is identified with $\ZZ[\Gg\setminus \Gg']$ and $H_*(\Gg,\Gg^\prime; M)$ is isomorphic to Matui's homology $H_*(\Gg/\Gg',\ZZ)$.
  \end{rmk}

Consider now the groupoid factor situation with $\pi:\Gg\to \Gg'$ a proper, surjective and \'etale homomorphism such that  $\pi$ induces a bijection from $r^{-1}(x)$ to $r^{-1}(\pi(x))$. If $M$ is a $\Gg'$-module,  the map $\pi^{(n)}:\Gg^{(n)}\to \Gg'^{(n)}$ induces  injective homomorphisms $\ZZ[\Gg'^{(n)}]\to \ZZ[\Gg^{(n)}]$ and $\ZZ[\Gg'^{(n)}]\otimes M\to \ZZ[\Gg^{(n)}]\otimes \pi^*M$, so we have an exact sequence
\[0\to \ZZ[\Gg'^{(n)}]\otimes M\stackrel{\hat{\pi}^{(n)}}{\longrightarrow} \ZZ[\Gg^{(n)}]\otimes \pi^*M\to(\ZZ[\Gg^{(n)}]\otimes \pi^*M)/(\ZZ[\Gg'^{(n)}]\otimes M)\to 0\]
compatible with the boundary maps. We define the relative homology $H_n(\Gg ,\Gg'; M)$ to be the homology of the chain complex \[(\ZZ[\Gg^{(n)}]\otimes \pi^*M)/(\ZZ[\Gg'^{(n)}]\otimes M)\] with induced boundaries. 
\begin{thm} For $\pi:\Gg\to \Gg'$ a proper, surjective  \'etale homomorphism such that  $\pi$ induces a bijection from $r^{-1}(x)$ to $r^{-1}(\pi(x))$ and $M$ a $\Gg'$-module,
we have
 a long exact sequence

\[\dots\to H_n(\Gg', M)\to H_n(\Gg,\pi^*M)\to  H_n(\Gg ,\Gg'; M)\to
H_{n-1}(\Gg^\prime, M)\to \cdots\]

\end{thm}

\bigskip

 \section{Relative cohomology of ample groupoids}
 \bigskip

We first recall the definition of cohomology from \cite{DI}.

\begin{dfn}
Let $\Gg$ be an ample groupoid and let $M$ be a
$\Gg$-module. Consider the dual complex
Hom$_{\Gg}(\ZZ[\Gg^{(*)}],M)=\text{Hom}_{\ZZ[\Gg]}(\ZZ[\Gg^{(*)}],M)$
with (co)differentials \[\delta_n:\text
  {Hom}_{\Gg}(\ZZ[\Gg^{(n+1)}],M)\to
  \text{Hom}_{\Gg}(\ZZ[\Gg^{(n+2)}],M),
  \delta_n(\varphi)=\varphi\circ b_{n+1}\] for $\varphi\in \text
  {Hom}_{\Gg}(\ZZ[\Gg^{(n+1)}],M)$, where $b_n :
\ZZ[\Gg^{(n+1)}] \to \ZZ[\Gg^{(n)}]$ are the differentials
defined in \eqref{bardiff}. We define the cohomology groups $H^n(\Gg,M)$
as the cohomology of this dual complex,
i.e. $H^n(\Gg,M)=\ker\delta_n/\text{im }\delta_{n-1}$. 
\end{dfn}
\begin{rmk}
Note that $H^0(\Gg,M)\cong M^{\Gg}\cong \text{Hom}_\Gg(\ZZ[\Gg^{(0)}], M)$, where $M^{\Gg}$ denotes the set of invariants of $M$.
\end{rmk}

We also have a functoriality property: given an \'etale groupoid
homomorphism $\phi:\Gg_1\to \Gg_2$ between ample 
groupoids and $M$ a $\Gg_2$-module, we get homomorphisms

\[\hat{\phi}^{(n)}:\text{Hom}_{\Gg_2}(\ZZ[\Gg_2^{(n)}], M)\to
  \text{Hom}_{\Gg_1}(\ZZ[\Gg_1^{(n)}],  \phi^*M),\]
  where $\phi^* M$ is the pullback $\Gg_1$-module, and cohomology group
homomorphisms \[\phi^*:H^*(\Gg_2,M)\to 
H^*(\Gg_1,\phi^*M)\]
such that $\phi\mapsto \phi^*$ reverses composition,  see Corollary
3.14 in \cite{DI}.

Recall that a sheaf of abelian groups over a   space $X$ is a
topological space $\Aa$ with a local homeomorphism $\pi:\Aa\to X$ such
that each fiber $\Aa_x=\pi^{-1}(x)$ is an abelian group and the group
operations are continuous. If $\Gg$ is an \'etale 
groupoid, a $\Gg$-sheaf is a sheaf $\Aa$ over $\Gg^{(0)}$ such that
for each $g\in \Gg$ there are isomorphisms $\alpha_g:\Aa_{s(g)}\to
\Aa_{r(g)}$ with the properties 
\[x\in \Gg^{(0)}\Rightarrow \alpha_x=\text{id},\;\;(g_1,g_2)\in
  \Gg^{(2)}\Rightarrow
  \alpha_{g_1}\circ\alpha_{g_2}=\alpha_{g_1g_2},\]\[\alpha:\Gg\ast\Aa\to\Aa,\;
  (g,a)\mapsto \alpha_g(a)\;\text{is continuous}.\] 
We write $g\cdot a$ for $\alpha_g(a)$ as is customary. 

For ample groupoids $\Gg$, Steinberg proved in \cite{S14} that the category of (unitary) $\Gg$-modules is equivalent to the category of $\Gg$-sheaves $\Mm$. Specifically, given a $\Gg$-sheaf $\Aa$ with $\pi:\Aa\to \Gg^{(0)}$,
the space $\Gamma_c(\Aa,\pi)$ of compactly supported continuous
sections $\xi:\Gg^{(0)}\to \Aa$ becomes a $\Gg$-module using 
\[(f\xi)(x)=\sum_{r(g)=x} f(g)(g\cdot \xi(s(g)))\]
for $f\in \ZZ[\Gg]$. Conversely, any $\Gg$-module $M$ determines a $\Gg$-sheaf $\Mm$ by using the compact open subsets $U$ of $\Gg^{(0)}$ to define the fibers (or germs) $\ds M_x=\varinjlim_{x\in U} \chi_UM$ and then $\ds \Mm=\bigsqcup_{x\in \Gg^{(0)}}M_x$ becomes a $\Gg$-sheaf with appropriate topology and $\Gg$-action. A basis for the topology on $\Mm$ is given by the sets
\[(U,m)=\{[m]_x:x\in U\},\]
where $U\subseteq \Gg^{(0)}$ is compact open and $[m]_x\in M_x$ denotes the image of $m\in \chi_UM$ in the inductive limit. The $\Gg$-action is defined by \[g\cdot [m]_{s(g)}=[\chi_Vm]_{r(g)},\] where $V$  is a compact open bisection with $g\in V$.
Moreover, the proof of
\cite[Theorem 3.5]{S14} implies that the module $M$ is isomorphic with
the module $\Gamma_c(\Mm,\pi)$ via the isomorphism $\eta_M:M\to
\Gamma_c(\Mm,\pi)$, $\eta_M(m)=s_m$, where $\pi:\Mm\to \Gg^{(0)}$ is
the projection and $s_m(x)=[m]_x$ for all $x\in \Gg^{(0)}$.

We proved in \cite{DI} that for ample groupoids, $H^*(\Gg,M)$ is isomorphic with the sheaf cohomology $H^*_c(\Gg,\Mm)$ defined using cocycles taking values in the corresponding sheaf.

\bigskip

Consider now  $\Gg^\prime\subseteq \Gg$  a clopen subgroupoid such that
$\Gg^{\prime (0)}=\Gg^{(0)}$. We have $\ZZ[\Gg']\subseteq \ZZ[\Gg]$. If we assume that $\Gg$ is locally compact and second countable, then $\Gg$ is
$\sigma$-compact.  It follows that $\ZZ[\Gg]$ becomes a projective
$\Gg'$-module (see Lemma \ref{lem:projective} and Remark
\ref{n-proj}).

\begin{dfn}
Given a
$\Gg'$-module $M$, the $\ZZ[\Gg]$-module $\ZZ[\Gg]\text{Hom}_{\Gg^\prime}(\ZZ[\Gg],M)$
is called the co-induced module, denoted $\text{Coind}_{\Gg^\prime}^\Gg M$.  The
left multiplication is defined by $(f\varphi)(h)=\varphi(hf)$ for $\varphi\in
\text{Hom}_{\Gg^\prime}(\ZZ[\Gg],M)$ and $f,h\in \ZZ[\Gg]$.
\end{dfn}
\begin{rmk}
If the unit space $\go$ is compact, then the co-induced module is
simply $\text{Hom}_{\Gg^\prime}(\ZZ[\Gg],M)$ (see
\cite[Section III.5]{Br} for the group case). If the unit space  is
locally compact but not compact, then
\[
\text{Coind}_{\Gg^\prime}^\Gg M=\bigcup_{\substack{U\subset \go\\
    U\text{ compact and
      open}}}\text{Hom}_{\Gg^{\prime}}(\ZZ[\Gg]\chi_{U},M).
\]
To keep the notation simple, we don't write explicitly $\chi_{U}$ when
considering an element $\varphi$ of $\text{Coind}_{\Gg^\prime}^\Gg
M$. However, when the unit space is not compact, we always apply an element
$\varphi$ to compactly supported functions such that
$s(\operatorname{supp}(f))\subseteq U$, for a fixed compact open
subset of $\go$. That is, $\varphi(f)=\varphi(f\chi_{U})$ for a fixed
compact open subset $U$ of $\go$. 
\end{rmk}
There is a
natural $\Gg'$-map $\psi:\text{Coind}_{\Gg'}^{\Gg}M\to M$ defined via
$\psi(\varphi)(x)=\varphi(e)(x)$ for all $x\in \go$, where we identify $M$ with
$\Gamma_c(\mathcal{M},\pi)$ and $e\in \ZZ[\Gg]$ is a local unit such that $x$ belongs to
the support of $e$. Since
$\ZZ[\Gg^{(n)}]$ is a $\Gg$-module, by restricting the scalars, it becomes also a $\Gg'$-module.  Given a
$\Gg$-module $M$ and a $\Gg'$-map $f:\ZZ[\Gg^{(n)}]\to M$, there is a unique
$\Gg$-map $g:\ZZ[\Gg^{(n)}]\to \text{Coind}_{\Gg^\prime}^\Gg M$ such that
$\psi\circ g=f$. The map $g$ is defined via $g(m)(h)=f(hm)$ for $m\in
\ZZ[\Gg^{(n)}]$ and $h\in \ZZ[\Gg]$. We get an isomorphism 

\[\lambda_n:\text{Hom}_{\Gg^\prime}(\ZZ[\Gg^{ (n)}],M)\to
  \text{Hom}_\Gg(\ZZ[\Gg^{(n)}],\text{Coind}_{\Gg'}^\Gg M),\]
defined by $\lambda_n(f)=g$,  see also formula (3.6) on page 64 of \cite{Br} for the group case. Since all $\ZZ[\Gg^{(n)}]$ are projective $\Gg'$-modules (see Remark \ref{n-proj} ), by the fundamental lemma of homological algebra (see Lemma 2.11 and Proposition 2.16 in \cite{M25}), we can use  $\text{Hom}_{\Gg^\prime}(\ZZ[\Gg^{ (n)}],M)$ instead of
  $\text{Hom}_{\Gg^\prime}(\ZZ[\Gg^{\prime (n)}],M)$ to define the cohomology $H^*(\Gg^\prime,M)=\ker \delta_n'/\text{im}\delta_{n-1}'$, where 
 \[\delta_n':\text{Hom}_{\Gg^\prime}(\ZZ[\Gg^{ (n+1)}],M)\to \text{Hom}_{\Gg^\prime}(\ZZ[\Gg^{ (n+2)}],M),\;\delta_n'(\varphi)=\varphi\circ b_{n+1}\]
with $b_n$ defined in (\ref{bardiff}).
We write $M^*$ for $\text{Coind}_{\Gg^\prime}^\Gg M$ in order to
simplify the notation. The above isomorphism $\lambda_n$ can be used to obtain the following result.

\begin{lem}\label{lem:Shapiro}(Shapiro's Lemma). Let $\Gg'\subseteq \Gg$ be clopen such that
$\Gg^{\prime (0)}=\Gg^{(0)}$. We have
$H^n(\Gg,M^*)\cong H^n(\Gg^\prime,M)$ for all $n$, where $M$ is a $\Gg'$-module
and $M^*={\rm  Coind}_{\Gg^\prime}^\Gg M$.
\end{lem}

\begin{proof}
We have a commutative diagram which induces the isomorphism
\[\text{Hom}_{\Gg'}(\ZZ[\Gg^{(n)}], M)\stackrel {\delta_{n-1}'}{\rightarrow} \text{Hom}_{\Gg'}(\ZZ[\Gg^{(n+1)}], M)\]
\[\lambda_n\downarrow \hspace{45mm}\downarrow \lambda_{n+1}\]
\[\text{Hom}_{\Gg}(\ZZ[\Gg^{(n)}], M^*)\stackrel {\delta_{n-1}}{\rightarrow} \text{Hom}_{\Gg}(\ZZ[\Gg^{(n+1)}], M^*),\]
where  $\delta_{n-1}'$ are the codifferentials for $\Gg'$ and $\delta_{n-1}(\varphi)=\varphi\circ b_n$ for $\varphi\in \text{Hom}_{\Gg}(\ZZ[\Gg^{(n)}], M^*)$. 
Indeed, since $\psi\circ g\circ b_n=f\circ b_n$ we get
\[(\delta_{n-1}\circ \lambda_n)(f)=\delta_{n-1}(g)=g\circ b_n=\lambda_{n+1}(f\circ b_n)=(\lambda_{n+1}\circ \delta_{n-1}')(f).\]
\end{proof}
We have the analog of Proposition 6.1 in \cite{Br} for groupoids:
\begin{lem}\label{es2}
For an ample groupoid $\Gg$ with $\sigma$-compact unit space and any exact sequence $0\to M'\to M\to M''\to 0$ of $\Gg$-modules there is a natural map $\partial^n :H^n(\Gg,M'')\to H^{n+1}(\Gg, M')$ such that the sequence
\[0\to H^0(\Gg,M')\to H^0(\Gg,M)\to H^0(\Gg,M'')\stackrel{\partial^0}{\to} H^1(\Gg,M')\to H^1(\Gg,M)\to\cdots\]
is exact.

\begin{proof}
Using the bar resolution \eqref{bar} which is projective, this follows from the  exact sequence of cochain complexes
\[0\to \text{Hom}_\Gg(\ZZ[\Gg^{(*)}],M')\to \text{Hom}_\Gg(\ZZ[\Gg^{(*)}],M)\to \text{Hom}_\Gg(\ZZ[\Gg^{(*)}],M'')\to 0\]
and Theorem 1.3.1 in \cite{W}.
\end{proof}
\end{lem}
Given a $\Gg$-module $M$, define $\gamma:M\to M^*$ via $\gamma(m)(f)=fm$ for all $m\in M$ and
$f\in \ZZ[\Gg]$. Set
$L:=\operatorname{coker}\gamma=M^*/\operatorname{Im}\gamma$. We have a short exact sequence of $\Gg$-modules
\begin{equation}\label{eq:main_SES}
0\to M\to M^*\to L\to 0.
\end{equation}
\begin{dfn}
Given an ample groupoid $\Gg$ with $\sigma$-compact unit space and
$\Gg'\subseteq \Gg$ a clopen subgroupoid with the same unit space, we
define the relative cohomology $H^*(\Gg,\Gg^\prime; M)$ with coefficients in a $\Gg$-module $M$ to be the
translation by 1 of the 
cohomology of the cochain complex $\text{Hom}_\Gg(\ZZ[\Gg^{(*)}], L)$ with the maps
induced from $\delta_n$. That is,
$H^{n+1}(\Gg,\Gg^\prime; M):=H^n(\Gg,L)$, for all $n\ge 0$.  
  \end{dfn} 
 \begin{rmk}
  In particular, notice that $H^0(\Gg, \Gg';M)=0$ and for $\Gg'=\Gg$ we get $H^n(\Gg,\Gg;M)=0$ for all $n$.
  \end{rmk}

  \begin{thm}\label{cor:LExS}  For $\Gg'\subseteq \Gg$ clopen with the same unit space and for $M$ a $\Gg$-module, using Lemma \ref{es2},  we get a long exact sequence 
  \[ 0\to H^0(\Gg, M)\to H^0(\Gg, M^*)\to H^0(\Gg, L)\to H^1(\Gg, M)\to\cdots\]
  which gives the long exact sequence 
  \[0\to H^0(\Gg,M)\to H^0(\Gg', M)\stackrel{\rho^0}{\to} H^1(\Gg, \Gg';M)\stackrel{\partial^0}{\to} H^1(\Gg, M)\to \cdots\]
  \end{thm}
  
   \begin{cor}\label{cor:H2G0}
    If $\Gg^\prime=\go$, then $H^n(\Gg,\go; M)\cong H^n(\Gg, M)$ for all $n\ge 2$.
\end{cor}
\begin{proof}
The same proof as in Example 5.1 of \cite{DI} shows that $H^n(\go,M)=0$ for all
$n\ge 1$. The conclusion follows from Theorem \ref{cor:LExS}.
\end{proof}

  A useful characterization of $\operatorname{Im}\gamma$ is given in the next
  lemma.
  \begin{lem}
  Assume that $M$ is a $\Gg$-module and $\gamma :M\to M^*, \gamma(m)(f)=fm$ is the map defined above. Then
$\ds \operatorname{Im}\gamma=\text{Hom}_\Gg (\ZZ[\Gg],M)\cap M^{*}.$
  \end{lem}
  \begin{proof}
   Let $m\in M$. It is easy to see that $\gamma(m)\in
   \text{Hom}_\Gg(\ZZ[\Gg],M)$:
   \[
       \gamma(m)(fg)=(fg)m=f(gm)=f\bigl(\gamma(m)(g)\bigr)
   \]
   for all $f,g\in \ZZ[\Gg]$. Moreover, if $\go$ is not compact,
   $\gamma(m)\in \text{Hom}_{\Gg}(\ZZ[\Gg]\chi_{U},M)$, where $U$ is
   the support of $m$ viewed as an element in $\Gamma_{c}(\Mm, \pi)$ via
   Steinberg's equivalence. 

   For the converse, we identify $M$ with $\Gamma_c(\Mm,\pi)$. Let $\varphi\in
   \text{Hom}_\Gg (\ZZ[\Gg],M)\bigcap M^{*}$ and define $m\in \Gamma_c(\Mm, \pi)$ via
   $m(x)=\varphi(e)(x)$, where $e$ is a local unit in $\ZZ[\Gg]$ such that $x\in
   \text{supp}\; e$. Then
   \[
       (\gamma(m)f)(x)=(fm)(x)=(f\varphi(e))(x)=\varphi(f)(x)
   \]
   for all $f\in \ZZ[\Gg]$.
  \end{proof}
  
Consider now the factor groupoid situation with $\pi:\Gg\to \Gg'$ a proper, surjective \'etale homomorphism  such that all $\pi^{(n)}:\Gg^{(n)}\to \Gg'^{(n)}$ are surjective, and $M$ a $\Gg'$-module. Using Corollary 3.14 and Remark 3.16 in \cite{DI}, we get injective maps \[\hat{\pi}^{(n)}: \text{Hom}_{\Gg'}(\ZZ[\Gg'^{(n)}], M)\to \text{Hom}_{\Gg}(\ZZ[\Gg^{(n)}],\pi^*M),\] 
where $\pi^*M$ is the pullback module, and a short exact sequence
\[0\to \text{Hom}_{\Gg'}(\ZZ[\Gg'^{(n)}],M)\stackrel{\hat{\pi}^{(n)}}{\longrightarrow} \text{Hom}_{\Gg}(\ZZ[\Gg^{(n)}], \pi^*M)\to\]\[\to \text{Hom}_{\Gg}(\ZZ[\Gg^{(n)}], \pi^*M)/\text{Hom}_{\Gg'}(\ZZ[\Gg'^{(n)}],M)\to 0\]
compatible with the coboundary maps. We define the relative cohomology $H^n(\Gg ,\Gg'; M)$ to be the cohomology of the cochain complex \[\text{Hom}_{\Gg}(\ZZ[\Gg^{(n)}], \pi^*M)/\text{Hom}_{\Gg'}(\ZZ[\Gg'^{(n)}],M)\] with induced coboundaries. 
\begin{thm}
For  the factor groupoid situation with $\pi:\Gg\to \Gg'$ a proper surjective \'etale homomorphism  such that $\pi^{(n)}:\Gg^{(n)}\to \Gg'^{(n)}$ are surjective and $M$ a $\Gg'$-module, we get
 a long exact sequence
\[\dots\to H^n(\Gg',M)\to H^n(\Gg, \pi^*M)\to H^n(\Gg ,\Gg'; M)\to H^{n+1}(\Gg', M)\to \cdots\]
\end{thm}
\begin{example}
For $\Gg$ an ample groupoid and $c:\Gg\to \ZZ\;$ a homomorphism, consider the skew product groupoid $\Gg\times_c\ZZ$ and let $\pi:\Gg\times_c\ZZ\to \Gg, \pi(g,k)=g$. Then we can verify that $\pi^{(n)}:(\Gg\times_c\ZZ)^{(n)}\to \Gg^{(n)}$ is onto for each $n\ge 1$. For $M$ a $\Gg$-module, we get the exact sequence
\[\cdots\to H^n(\Gg, M)\to H^n(\Gg\times_c\ZZ, \pi^*M)\to H^n(\Gg\times_c\ZZ, \Gg;M)\to H^{n+1}(\Gg, M)\to \cdots\]
where $\pi^*M$ is the pull-back module.

Recall that in Theorem 4.2 in \cite{DI} we obtained a similar exact sequence

\[\cdots \rightarrow H^n(\Gg, M)\rightarrow H^n(\Gg\times_c\ZZ, \pi^*M)\stackrel{id-c^{*(n)}}{\longrightarrow}H^n(\Gg\times_c\ZZ, \pi^*M)\rightarrow H^{n+1}(\Gg, M)\rightarrow\cdots\]
\end{example}

\bigskip

  \section{Relative sheaf cohomology}
\label{sec:cont-cocycle-relat}

\bigskip

Recall that if $\Aa$ is a $\Gg$-sheaf, the set of continuous
$n$-cochains with values in $\Aa$ is
\[
  C^n(\Gg,\Aa)=\{f:\Gg^{(n)}\to \Aa\;\text{continuous such that}\;\,f(g_1,\dots,g_n)\in \Aa_{r(g_1)}\}
\]
with  differentials (or coboundary maps)  defined for $n\ge 1$ by
\[\delta_c^n:C^n(\Gg, \Aa)\to C^{n+1}(\Gg,
  \Aa),\;(\delta_c^nf)(g_0,g_1,...,g_n)=\]
\[=g_0\cdot f(g_1,...,g_n)+\sum_{i=1}^n(-1)^if(g_0,...,g_{i-1}g_i,...,g_n)+(-1)^{n+1}f(g_0,...,g_{n-1}),\]
and for $n=0$ by $(\delta_c^0f)(g_0)=g_0f(s(g_0))-f(r(g_0))$.

If $\Gg^\prime$ is a clopen subgroupoid of $\Gg$ with the same unit space, we define the set of
continuous relative $n$-cochains in $\Aa$ as the sequence of abelian
subgroups of $C^n(\Gg,\Aa)$,
\[
  C^n(\Gg,\Gg^\prime;\Aa):=\{f\in C^n(\Gg,\Aa),\:\,f|_{\Gg^{\prime (n)}}=0.\}
\]
Note that $\delta_c^n(C^n(\Gg,\Gg^\prime;\Aa))\subseteq
C^{n+1}(\Gg,\Gg^\prime;\Aa)$. Therefore, if we denote with
$\delta_{c,\Gg^\prime}^*$ the restriction of $\delta_c^*$ to
$C^n(\Gg,\Gg^\prime;\Aa)$,
$(C^n(\Gg,\Gg^\prime;\Aa),\delta_{c,\Gg^\prime}^n)$ is a cochain
complex and we define the
continuous cocycle relative sheaf cohomology via
$H^n_c(\Gg,\Gg^\prime;\Aa):=\operatorname{ker}(\delta_{c,\Gg^\prime}^n)/\operatorname{im}(\delta_{c,\Gg^\prime}^{n-1})$.

\begin{thm}\label{thm:cont_cocycle} Given $\Gg$ an ample groupoid with $\Gg^{(0)}$ $\sigma$-compact and
$\Gg'\subseteq \Gg$ a clopen subgroupoid with the same unit space, if $\Aa$ is a
$\Gg$-sheaf, then we have  $H^*(\Gg,\Gg^\prime ; M)\cong
H^*_c(\Gg,\Gg^\prime;\Aa)$, where $M=\Gamma_c(\Aa,\pi)$ and $\pi:\Aa\to
\Gg^{(0)}$ is the projection map.
\end{thm}
\begin{proof}
We use \cite[Theorem III.7.5]{Br} to prove this theorem,
applied to the functors $F^*$ and $T^*$, where
\[
F^n(M):=H^{n+1}(\Gg,\Gg^\prime;M)
\quad\text{and}\quad
T^n(M):=H_c^{n+1}(\Gg,\Gg^\prime;\Aa)
\]
for all $n\ge 0$.

Proposition \ref{prop:L_exact} together with
Lemma \ref{es2} implies that $F^*$ is cohomological,
and Proposition \ref{prop:coeffac_2} implies that
$F^*$ is co-effaceable in positive degrees.

We check next that $T^{*}$ satisfies the same hypotheses: it is
cohomological and co-effaceable in positive degrees. First, recall
from \cite[Theorem 3.12]{DI} that $\text{Hom}_{\Gg}(\ZZ[\Gg^{(n+1)}],M)\cong
C^{n}(\Gg,\Aa)$ and the isomorphism is natural. Since $\ZZ[\Gg^{(n+1)}]$ is projective, it follows
that the functor $M\to C^{n}(\Gg,\Aa)$ is exact. Because $\Gg^{\prime}$
is clopen in $\Gg$, the subspace $\Gg^{\prime (n)}$ is clopen in
$\Gg^{(n)}$. Hence the restriction map $\rho^n$ from $C^{n}(\Gg,\Aa)$ to
$C^{n}(\Gg^{\prime},\Aa)$ has a natural right inverse given by
extension with zero. Therefore
\[
  C^{n}(\Gg,\Aa)\cong C^{n}(\Gg^{\prime},\Aa)\oplus C^{n}(\Gg,\Gg^{\prime};\Aa).
\]
It follows that the functor $M\to C^{n}(\Gg,\Gg^{\prime};\Aa)$ is
exact as a direct summand of an exact functor, for all $n\ge
1$. Hence a short exact sequence of $\Gg$-modules induces
a short exact sequence of relative cochain complexes
and, thus, a natural long exact sequence
in relative cocycle cohomology. Therefore $T^{*}$ is cohomological.

Moreover, since $C^{n}(\Gg,\Gg^{\prime};\Aa)$ is the kernel of the
restriction map $\rho^n:C^{n}(\Gg,\Aa)\to 
C^{n}(\Gg^{\prime},\Aa)$ and $C^{0}(\Gg,\Gg';\Aa)=0$,  we obtain a short exact sequence
\[
  0\to C^{n}(\Gg,\Gg^{\prime};\Aa)\to
  C^{n}(\Gg,\Aa)\stackrel{{\rho}^{n}}{\longrightarrow}
  C^{n}(\Gg^{\prime},\Aa)\to 0
\]
for all $n\ge 0$. Since $\rho^n$ commutes with the coboundary operators,
it follows that we 
have a long exact sequence analogous to the one in Theorem \ref{cor:LExS}:
\[0\to H^0_{c}(\Gg,\Aa)\to H^0_{c}(\Gg', \Aa)\to H^1_{c}(\Gg, \Gg';\Aa)\to H^1_{c}(\Gg, \Aa)\to \cdots\]
Using \cite[Theorem 3.12]{DI}, the rest of the proof that $T^{*}$ is
co-effaceable in positive degrees 
follows the exact steps of the proof
of Proposition \ref{prop:coeffac_2}  using sheaves instead of
modules: if $\Ii$ is an injective sheaf, Theorem 3.12 of \cite{DI}
implies that $H^{n}_{c}(\Gg,\Ii)=0$ and $H_{c}^{n}(\Gg^{\prime},\Ii)=0$
for all $n\ge 1$.

The last step needed to apply Theorem III.7.5 of \cite{Br} is to
define a natural isomorphism $\theta$ from
$F^{0}=\ker\delta_{0}\subseteq \text{Hom}_{\Gg}(\ZZ[\Gg],L)$ 
to $T^{0}=\ker\delta_{c}^{1}\subseteq C^{1}(\Gg,\Gg^{\prime};\Aa)$. We will
define $\theta^{1}:\text{Hom}_{\Gg}(\ZZ[\Gg],L)\to
C^{1}(\Gg,\Gg^{\prime};\Aa)$, and we will prove that it is injective and
restricts to a surjective natural map from $F^{0}$ to $T^{0}$. 

Let $\varphi\in
\text{Hom}_{\Gg}(\ZZ[\Gg],L)$. Therefore $\varphi(hf)=h\varphi(f)$ for
all $h\in \ZZ[\Gg]$ and $f\in \ZZ[\Gg]$. Recall that we defined $\gamma:M\to
M^*$ via $\gamma(m)(f)=fm$ and we denoted
$L=\operatorname{coker}\gamma$. We can identify the image of $\gamma$,
$\operatorname{Im}\gamma$, with $\text{Hom}_\Gg(\ZZ[\Gg],M)\bigcap M^{*}$. Hence,
for $f\in \ZZ[\Gg]$ there is 
$\tilde{\varphi}(f)\in M^{*}$ such that
\begin{equation}
  \label{eq:varphi_hom}
  \varphi(f)=\tilde{\varphi}(f)+\operatorname{Im}\gamma.
\end{equation}
It follows that
\begin{equation}\label{eq:varphi_difference}
  h\tilde{\varphi}(f)-\tilde{\varphi}(hf)\in
  \operatorname{Im}\gamma
\end{equation}
independently of the
choice of $\tilde{\varphi}$ since any other choice differs by an
element in $\operatorname{Im}\gamma$.

For $g\in \Gg$, let $V\in \Bis (\Gg)$ such that $g\in
V$. Recall that, using the notation from Lemma  \ref{lem:section_xV}, we write $\langle g\rangle_{{V}}$ instead
of $\chi_{V}$ and $\langle s(g)\rangle_{s(V)}$ instead of
$\chi_{s(V)}$.   Define $\theta^{1}(\varphi)\in
C^{1}(\Gg,\Gg^{\prime};\Aa)$ via
\begin{equation}
  \label{eq:theta1}
  \theta^{1}(\varphi)(g)=\bigl(\tilde{\varphi}(\langle
  s(g)\rangle_{s(V)})(\langle g\rangle_{V})-\langle
  g\rangle_{V}\tilde{\varphi}(\langle
  s(g)\rangle_{s(V)})(\langle s(g)\rangle_{s(V)})\bigr)(r(g)).
\end{equation}
It is immediate that the definition is independent of the choice of
representative $\tilde{\varphi}$.
An application of \cite[Lemma 3.4]{S14} implies that the above formula
is independent of the choice of the bisection $V$ that contains
$g$. So, to simplify the notation, we write
\begin{equation}\label{eq:theta1_2}
  \theta^{1}(\varphi)(g)=\tilde{\varphi}(\langle
  s(g)\rangle)(\langle g\rangle)-\langle
  g\rangle\tilde{\varphi}(\langle s(g)\rangle)(\langle s(g)\rangle).
\end{equation}
Note that if $g\in \Gg^{\prime}$ we can choose $V\in \Bis
(\Gg^{\prime})$, and, thus,
$\theta^{1}(\varphi)(g)=0$ since
\[
  \langle
  g\rangle\tilde{\varphi}(\langle s(g)\rangle)(\langle
  s(g)\rangle)= \tilde{\varphi}(\langle
  s(g)\rangle)(\langle g\rangle).
\]
Continuity of $\theta^{1}(\varphi)$ is clear. Hence
$\theta^{1}(\varphi)\in C^{1}(\Gg,\Gg^{\prime};\Aa)$.

In order to prove that $\theta^{1}$ is injective, we describe a
technical formula that is a consequence of equation
\eqref{eq:varphi_difference}. Let $V_{0},V_{1},V_{2}\in \Bis (\Gg)$
such that $s(V_{0})=r(V_{1})$ and $s(V_{1})=r(V_{2})$. Let
$h=\chi_{V_{2}}$, $f=\chi_{s(V_{2})}$. Then
\begin{multline*}
  \bigl(\chi_{V_{2}}\tilde{\varphi}(\chi_{s(V_{2})})-\tilde{\varphi}(\chi_{V_{2}})\bigr)(\chi_{V_{0}}\chi_{V_{1}})=\chi_{V_{0}}\bigl(\chi_{V_{2}}\tilde{\varphi}(\chi_{s(V_{2})})(\chi_{V_{1}}) -\tilde{\varphi}(\chi_{V_{2}})(\chi_{V_{1}})
  \bigr)\\
  =\chi_{V_{0}}\tilde{\varphi}(\chi_{s(V_{2})})(\chi_{V_{1}}\chi_{V_{2}})-\chi_{V_{0}}\tilde{\varphi}(\chi_{V_{2}})(\chi_{V_{1}}).
\end{multline*}
On the other hand
\begin{multline*}
  \chi_{V_{2}}\tilde{\varphi}(\chi_{s(V_{2})})(\chi_{V_{0}}\chi_{V_{1}})-\tilde{\varphi}(\chi_{V_{2}})(\chi_{V_{0}}\chi_{V_{1}})\\=\tilde{\varphi}(\chi_{s(V_{2})})(\chi_{V_{0}}\chi_{V_{1}}\chi_{V_{2}})-\tilde{\varphi}(\chi_{V_{2}})(\chi_{V_{0}}\chi_{V_{1}}).
\end{multline*}
Hence
\begin{multline}\label{eq:technical0}
  \chi_{V_{0}}\tilde{\varphi}(\chi_{s(V_{2})})(\chi_{V_{1}}\chi_{V_{2}})-\chi_{V_{0}}\tilde{\varphi}(\chi_{V_{2}})(\chi_{V_{1}})\\
  =\tilde{\varphi}(\chi_{s(V_{2})})(\chi_{V_{0}}\chi_{V_{1}}\chi_{V_{2}})-\tilde{\varphi}(\chi_{V_{2}})(\chi_{V_{0}}\chi_{V_{1}}).
\end{multline}
Assume now that $\theta^{1}(\varphi)=0$. Hence
\[
  \tilde{\varphi}(\langle s(g)\rangle)(\langle
  g\rangle)-\langle g\rangle \tilde{\varphi}(\langle
  s(g)\rangle)(\langle s(g)\rangle)=0
\]
for all $g\in \Gg$. We prove that
\[
  \tilde{\varphi}(\langle g\rangle)\in
  \operatorname{Im}\gamma=\text{Hom}_{\Gg}(\ZZ[\Gg],M)\cap M^{*}
\]
for all $g\in \Gg$. Let $(g_{0},g_{1},g_{2})\in \Gg^{(3)}$ and
consider $V_{0},V_{1},V_{2}\in \Bis (\Gg)$ such that $g_{i}\in V_{i}$,
$i=0,1,2$,  $s(V_{0})=r(V_{1})$, and $s(V_{1})=r(V_{2})$. We continue using the
notation from Lemma  \ref{lem:section_xV}: we write $\langle g_{i}\rangle$ instead of
$\chi_{V_{i}}$, $i=0,1,2$. Then we can write $\langle g_{0}g_{1}g_{2}\rangle$
instead of $\chi_{V_{0}}\chi_{V_{1}}\chi_{V_{2}}$ and apply equation
\eqref{eq:technical0}:
\begin{multline*}
  \tilde{\varphi}(\langle g_{2}\rangle)(\langle
  g_{0}g_{1}\rangle)-\langle g_{0}\rangle\tilde{\varphi}(\langle
  g_{2}\rangle)(\langle g_{1}\rangle)\\
  =\tilde{\varphi}(\langle s(g_{2})\rangle)(\langle
  g_{0}g_{1}g_{2}\rangle)-\langle g_{0}\rangle \tilde{\varphi}(\langle
  s(g_{2})\rangle )(\langle g_{1}g_{2}\rangle)\\
  =\tilde{\varphi}(\langle s(g_{2})\rangle)(\langle
  g_{0}g_{1}g_{2}\rangle)-\langle g_{0}\rangle \bigl(\langle
  g_{1}g_{2}\rangle\tilde{\varphi}(\langle s(g_{2})\rangle)(\langle
  s(g_{2})\rangle ) \bigr) \\
  =\tilde{\varphi}(\langle s(g_{2})\rangle)(\langle
  g_{0}g_{1}g_{2}\rangle)-\langle
  g_{0}g_{1}g_{2}\rangle\tilde{\varphi}(\langle
  s(g_{2})\rangle)(\langle s(g_{2})\rangle)=0.
\end{multline*}
Hence $\tilde{\varphi}(\langle g_{2}\rangle)\in
\operatorname{Im}\gamma$ and, thus, $\varphi(\langle g_{2}\rangle)=0$
for all $g_{2}\in \Gg$. Since $\ZZ[\Gg]$ is spanned by functions
$\chi_{V}$ with $V\in \Bis(\Gg)$, it follows that $\varphi=0$.
Hence $\theta^{1}:\text{Hom}_{\Gg}(\ZZ[\Gg],L)\to
C^{1}(\Gg,\Gg^{\prime};\Aa)$ is injective.  

We show that $\theta^{1}$ maps elements of $F^{0}$ into elements of
$T^{0}$. If $(g_{0},g_{1})\in \Gg^{(2)}$, we continue to use the notation $\langle g_{0}\rangle$ and
$\langle g_{1}\rangle$ instead of $\chi_{V_{0}}$ and $\chi_{V_{1}}$
for $V_{0}, V_{1}\in \Bis(\Gg)$ such that $s(V_{0})=r(V_{1})$, and
$\langle g_{0},g_{1}\rangle$ instead of $\chi_{V_{0}*V_{1}}\in \ZZ[\Gg^{(2)}]$, where $V_0*V_1$ is the fibered product. Then if
$\delta_{0}(\varphi)=0$, it follows that for all $(g_{0},g_{1})\in
\Gg^{(2)}$,
\[
  \delta_{0}(\varphi)(\langle g_{0},g_{1}\rangle)=\varphi(\langle
  g_{0}g_{1}\rangle)-\varphi(\langle g_{0}\rangle)=0.
\]
In particular,
\[
  \varphi(\langle g_{1}\rangle)=\varphi(\langle r(g_{1})\rangle).
\]
On the other hand,
\[
  \varphi(\langle g_{1}\rangle )=\langle
  g_{1}\rangle\varphi(\langle s(g_{1})\rangle).
\]
Thus $\varphi(\langle s(g_{0})\rangle)=\langle g_{1}\rangle
\varphi(\langle s(g_{1})\rangle).$
Hence we can choose representatives such that $\tilde{\varphi}(\langle
s(g_{0})\rangle)=\langle g_{1}\rangle\tilde{\varphi}(\langle s(g_{1})\rangle)$.
We show that $\delta_{c}^{1}(\theta^{1}(\varphi))=0$. We have
\begin{multline*}
  \delta_{c}^{1}(\theta^{1}(\varphi))(g_{0},g_{1})=g_{0}\theta^{1}(\varphi)(g_{1})-\theta^{1}
  (\varphi)(g_{0}g_{1})+\theta^{1}(\varphi)(g_{0})\\
  =\langle g_{0}\rangle \bigl(\tilde{\varphi}(\langle
  s(g_{1})\rangle)(\langle g_{1}\rangle)-\langle g_{1}\rangle
  \tilde{\varphi}(\langle s(g_{1})\rangle)(\langle
  s(g_{1})\rangle)\bigr)\\
  -\bigl(\tilde{\varphi}(\langle s(g_{1})\rangle)(\langle
  g_{0}g_{1}\rangle)-\langle g_{0}g_{1}\rangle\tilde{\varphi}(\langle
  s(g_{1})\rangle)(\langle s(g_{1})\rangle) \bigr)\\
  +\tilde{\varphi}(\langle s(g_{0})\rangle)(\langle
  g_{0}\rangle)-\langle g_{0}\rangle \tilde{\varphi}(\langle
  s(g_{0})\rangle)(\langle s(g_{0})\rangle)\\
  =\langle g_{0}\rangle \tilde{\varphi}(\langle
  s(g_{1})\rangle)(\langle g_{1}\rangle)-\tilde{\varphi}(\langle
  s(g_{1})\rangle)(\langle g_{0}g_{1}\rangle)\\ +\tilde{\varphi}(\langle s(g_{0})\rangle)(\langle
  g_{0}\rangle)-\langle g_{0}\rangle \tilde{\varphi}(\langle
  s(g_{0})\rangle)(\langle s(g_{0})\rangle)\\
  =\langle g_{0}\rangle \tilde{\varphi}(\langle
  s(g_{1})\rangle)(\langle g_{1}\rangle)-\tilde{\varphi}(\langle
  s(g_{1})\rangle)(\langle g_{0}g_{1}\rangle)\\
  +\langle g_{1}\rangle \tilde{\varphi}(\langle
  s(g_{1})\rangle)(\langle g_{0}\rangle)-\langle g_{0}\rangle\bigl(\langle
  g_{1}\rangle \tilde{\varphi}(\langle s(g_{1})\rangle)(\langle
  s(g_{0})\rangle)\bigr)\\
  =\langle g_{0}\rangle \tilde{\varphi}(\langle
  s(g_{1})\rangle)(\langle g_{1}\rangle)-\tilde{\varphi}(\langle
  s(g_{1})\rangle)(\langle g_{0}g_{1}\rangle)\\
  +\tilde{\varphi}(\langle s(g_{1})\rangle)(\langle
  g_{0}g_{1}\rangle)-\langle g_{0}\rangle \tilde{\varphi}(\langle
  s(g_{1})\rangle)(\langle g_{1}\rangle)=0.
\end{multline*}
Therefore $\theta^{1}(F^{0})\subseteq T^{0}$.

We prove next that $\theta^{1}:F^{0}\to T^{0}$ is surjective. Let $h\in
C^{1}(\Gg,\Gg^{\prime};\Aa)$ such that
$\delta_{c}^{1}(h)=0$. Therefore
\[
  g_{0}h(g_{1})-h(g_{0}g_{1})+h(g_{0})=0
\]
for all $(g_{0},g_{1})\in \Gg^{(2)}$. Therefore, for all $g_{0}\in
\Gg^{\prime}$, since $h(g_{0})=0$, $h(g_{0}g_{1})=g_{0}h(g_{1})$. Let
$V_{0},V_{1}\in \Bis(\Gg)$ such that $s(V_{0})=r(V_{1})$. If $x\in
r(V_{0})$ there exist unique elements $g_{0}\in V_{0}$ and $g_{1}\in V_{1}$
such that $r(g_{0})=x$ and $(g_{0},g_{1})\in \Gg^{(2)}$. As usual, we
write $\langle g_{0}\rangle $ and $\langle g_{1}\rangle$ instead of
$\chi_{V_{0}}$ and $\chi_{V_{1}}$. Define an element
$\tilde{\varphi}(\langle g_{1}\rangle)\in M^{*}$ via
\[
  \tilde{\varphi}(\langle g_{1}\rangle)(\langle g_{0}\rangle)(r(g_{0}))=h(g_{0}g_{1}).
\]
The fact that $\tilde{\varphi}(\langle {g_{1}}\rangle)\in M^{*}$
follows from the identity $h(g_{0}g_{1})=g_{0}h(g_{1})$ for all
composable elements $(g_{0},g_{1})$ for which $g_{0}\in \Gg^{\prime}$,
an identity that was proved above, and the fact that
$\tilde{\varphi}(\langle g_{1}\rangle)\in \text{Hom}_{\Gg}(\ZZ[\Gg]\chi_{r(V_{1})},M)$.
Define $\varphi$ via
$\varphi(\langle
g_{1}\rangle)=\tilde{\varphi}(\langle
g_{1}\rangle)+\operatorname{Im}\gamma$. It follows that $\varphi
\in \text{Hom}_{\Gg}(\ZZ[\Gg],L)$:
\[
  \tilde{\varphi}(\langle g\rangle \langle g_{1}\rangle)(\langle g_{0}\rangle)= \tilde{\varphi}(\langle g g_{1}\rangle)(\langle g_{0}\rangle)=h(g_{0}gg_{1})
\]
while
\[
  \bigl(\langle g\rangle \tilde{\varphi}(\langle g_{1}\rangle)\bigr)(\langle
  g_{0}\rangle)=\tilde{\varphi}(\langle g_{1}\rangle)(\langle g_{0}\rangle \langle g\rangle)=h(g_{0}gg_{1}).
\]
Moreover
\begin{multline*}
  \theta^{1}(\varphi)( g )=\tilde{\varphi}(\langle s(g)\rangle )(\langle
  g\rangle)-\langle g\rangle \tilde{\varphi}(\langle
  s(g)\rangle)(\langle s(g)\rangle )
  =h(g)-gh(s(g))=h(g)
\end{multline*}
since $h(s(g))=0$, for all $g\in \Gg$. Therefore
$\theta^{1}(\varphi)=h$.

We show next that $\varphi$ is a cocycle, that is,
$\delta_{0}(\varphi)=0$. Using the same notation as before,
\[
  \delta_{0}(\varphi)(\langle g_{0},g_{1}\rangle)=\varphi(\langle
  g_{0}g_{1}\rangle)-\varphi(\langle  g_{0}\rangle).
\]
Therefore, it suffices to show that $\tilde{\varphi}(\langle
g_{0}g_{1}\rangle)-\tilde{\varphi}(\langle g_{0}\rangle)\in
\operatorname{Im}\gamma=\text{Hom}_{\Gg}(\ZZ[\Gg],M)\bigcap M^{*}$. This is an
immediate consequence of the identity
\[
 \tilde{\varphi}(\langle
g_{0}g_{1}\rangle)(\langle g\rangle)- \tilde{\varphi}(\langle
g_{0}\rangle)(\langle g\rangle)=h(gg_{0}g_{1})-h(gg_{0})=gg_{0}h(g_{1})
\]
which follows since $h$ is a 1-cocycle.

The last step is to prove that $\theta^{1}$ is a natural isomorphism. Let $M$
and $N$ be $\Gg$-modules and assume that $\nu\in
\text{Hom}_{\Gg}(M,N)$. We write $\nu^{*}:M^{*}\to N^{*}$ for the homomorphism defined via
$\nu^{*}(f)=\nu \circ f$, and $\overline{\nu}:L(M)\to L(N)$, where
$L(M)$ is the cokernel of $\gamma_{M}:M\to M^{*}$ and similarly for
$L(N)$. Note that $\overline{\nu}$ is well defined since $\gamma$ is a
natural transformation. In order to simplify the notation, we will also use $\nu$ for
the map from $\Mm$ to $\Nn$ induced by $\nu$. Moreover, we write $\theta^{1}_{M}$ and,
respectively, $\theta^{1}_{N}$ for the isomorphism between
$H^{1}(\Gg,\Gg^{\prime};M)$ and $H_{c}^{1}(\Gg,\Gg^{\prime};\Mm)$, and
the corresponding one for $N$ and $\Nn$.

Let $\varphi\in \text{Hom}_{\Gg}(\ZZ[\Gg],L(M))$ be such that
$\delta_{0}(\varphi)=0$. Recall that $\varphi(\langle
g\rangle)=\tilde{\varphi}(\langle g\rangle)+\operatorname{Im}\gamma_{M}$,
where $\tilde{\varphi}(\langle g\rangle)\in M^{*}$ and $\theta^{1}_{M}$ is defined via
\eqref{eq:theta1} and we use the simplified notation as in
\eqref{eq:theta1_2}.
We have that
\[
  (\overline{\nu}\circ \varphi)(f)=\nu^{*}(\tilde{\varphi}(f))+\operatorname{Im}\gamma_{N}
\]
for all $f\in \ZZ[\Gg]$. Hence we can choose a representative such that
\[
  \widetilde{\overline{\nu}\circ \varphi}(f)=\nu\circ \tilde{\varphi}(f).
\]
Then
\begin{multline*}
  \nu(\theta^{1}_{M}(\varphi)(g))=\nu\circ
  \tilde{\varphi}(\langle s(g)\rangle)(\langle
  g\rangle)-\langle g\rangle\nu\circ \tilde{\varphi}(\langle
  s(g)\rangle)(\langle
  s(g)\rangle)\\=\theta^{1}_{N}(\overline{\nu}\circ \varphi)(g).
\end{multline*}
Hence $\theta^{1}$ is a natural isomorphism from $F^{0}$ to
$T^{0}$. Therefore the hypotheses of Theorem III.7.5 of \cite{Br} are
satisfied and the conclusion of our theorem follows.
\end{proof}
 
\begin{rmk}
    As a consequence of the theorem, we can describe $H^1(\Gg,\Gg^{(0)};\Aa)$
when $\Aa$ is the trivial constant sheaf $\underline{\ZZ}$, showing that Corollary
\ref{cor:H2G0} is false in general for $n=1$. Notice that
$C^0(\Gg,\Gg^{(0)};\underline{\ZZ})=0$. Moreover the set
$Z^{1}(\Gg,\Gg^{(0)};\underline{\ZZ})$ of relative 1-cocycles can be
identified with
\[
    Z^1(\Gg,\Gg^{(0)};\underline{\ZZ})=Z^1(\Gg,\underline{\ZZ}):=\{f:\Gg\to \ZZ\,:\,f(g_0g_1)=f(g_0)+f(g_1)\}.
\]
Indeed, if $f\in Z^1(\Gg,\underline{\ZZ})$ and $u\in \Gg^{(0)}$, then 
\[
    f(u)=f(uu)=2f(u).
\]
Hence $f(u)=0$ for all $u\in \Gg^{(0)}$ and, thus, $f\in
Z^1(\Gg,\Gg^{(0)};\underline{\ZZ})$. It follows that
\[
    H^1(\Gg,\Gg^{(0)};\underline{\ZZ})=Z^1(\Gg,\underline{\ZZ})\cong \text{Hom}(\Gg, \underline{\ZZ}),
\]
while 
\[
    H^1(\Gg,\underline{\ZZ})\cong
    \operatorname{Hom}(\Gg,\underline{\ZZ})/\{f\circ s-f\circ r\,, f\in C(\Gg^{(0)},\ZZ)\}.
    \]
\end{rmk}

\bigskip
\begin{rmk}
For the factor groupoid situation, assume that $\pi:\Gg\to \Gg^\prime$ is a continuous, proper, \'etale 
homomorphism of Hausdorff ample groupoids such that $\pi^{(n)}:\Gg^{(n)}\to \Gg^{\prime
(n) }$ is surjective for all $n\ge 0$ and let $\Aa$ be a $\Gg^\prime$-sheaf.
Recall that the pullback sheaf, $\pi^*\Aa$, is the $\Gg$-sheaf $\{(x,a):\,x\in
\go,a\in \Aa_{\pi(x)} \}$. Then the pullback map $\pi^{n,*}:C^n(\Gg^\prime,\Aa)\to
C^n(\Gg,\pi^*\Aa)$ defined via
\[
    \pi^{n,*}(f)(g_1,\dots,g_n)=(r(g_1),f\circ \pi^{(n)}(g_1,\dots,g_n))
\] is an injective group homomorphism that intertwines the corresponding
boundary maps for all $n\ge 0$. 

We define the continuous cocycle factor sheaf
cohomology $H_c^*(\Gg,\Gg^\prime;M)$, where $M=\Gamma_c(\Aa)$, to be the cohomology of the chain complex
$C^n(\Gg,\pi^*\Aa)/\pi^{n,*}C^n(\Gg^\prime, \Aa )$ with the corresponding
differentials. Theorem 3.12 of \cite{DI} implies that $H^*(\Gg,\Gg^\prime ;M)$
is isomorphic to $H_c^*(\Gg,\Gg^\prime ;\Aa)$.
\end{rmk}
\section{Examples}

\bigskip

\begin{example}\label{ex:Cuntz}(The Cuntz groupoid)

 Let $X=\{1,2,...,p\}^\NN$  and let $\sigma:X\to X,\; \sigma(x_1x_2\dots)=x_2x_3\dots\;$ be the unilateral shift. Consider the Cuntz groupoid
  \[\Gg_p=\{(x, m-n,y)\in X\times \ZZ\times X: \sigma^m(x)=\sigma^n(y)\}\]
 and the $UHF(p^\infty)$ subgroupoid
\[ \Ff_p=\bigcup_{n=0}^\infty R(\sigma^n),\; \text{where}\; 
R(\sigma^n)=\{(x,y)\in X\times X:\sigma^n(x)=\sigma^n(y)\}.\]
 
Then \[H_0(X,\ZZ)\cong C(X,\ZZ), \; H_0(\Gg_p, \ZZ)\cong\ZZ/(p-1), \; H_n(\Gg_p, \ZZ)\cong 0\;\text{for}\; n\ge 1,\]  \[H_0(\Ff_p,\ZZ)\cong\varinjlim (C(X,\ZZ),\sigma_*)\cong \ZZ\left[\frac{1}{p}\right],\; H_n(\Ff_p,\ZZ)\cong 0 \;\text{for}\; n\ge 1\] where $\ds \sigma_*(f)(y)=\sum_{\sigma(x)=y}f(x)$.
  
We obtain the following exact sequences for $X\subset \Ff_p\subset \Gg_p$
 \[0\to H_1(\Ff_p,X;\ZZ)\to C(X,\ZZ)\stackrel{h}{\rightarrow} \ZZ\left[\frac{1}{p}\right]\to 0,\]
 \[0\to H_1(\Gg_p,X;\ZZ)\to C(X,\ZZ)\to \ZZ/(p-1)\to 0,\]
 \[0\to H_1(\Gg_p, \Ff_p;\ZZ)\to \ZZ\left[\frac{1}{p}\right]\stackrel{q}{\rightarrow} \ZZ/(p-1)\to 0.\]
 Here the map $h$ is given by $h(\chi_{Z(\alpha_1\cdots\alpha_n)})=\frac{1}{p^n}$ for $Z(\alpha_1\cdots\alpha_n)$ a cylinder set, and $q$ is a quotient map. In particular, $H_1(\Ff_p,X;\ZZ)\cong \ker h$, $H_1(\Gg_p,X;\ZZ)\cong \ker(q\circ h)$ and $H_1(\Gg_p, \Ff_p;\ZZ)\cong (p-1)\ZZ\left[\frac{1}{p}\right]$.

 For
 cohomology, we have \[H^0(X,\ZZ)\cong C(X,\ZZ), \; H^0(\Gg_p, \ZZ)=\ZZ,\]  
\[
     H^n(\Gg_p,\ZZ)=0\,\text{ for all }n\ge 2,\] and
by Theorem \ref{thm_H1Gp}, \[H^1(\Gg_p,\ZZ)\cong C(X,\ZZ)/\la f-f\circ
\sigma\ra\cong \bigoplus_{n=1}^\infty\ZZ.\]
  Here we use the exact sequence
     \[0\to H^0(\Gg_p, \ZZ)\to H^0(X,\ZZ)\stackrel{1-\sigma^*}{\to}H^0(X,\ZZ)\to H^1(\Gg_p,\ZZ)\to 0\]
     from \cite{DKM} to identify $H^0(\Gg_p,\ZZ)$ with $\ker(1-\sigma^*)$ and $H^1(\Gg_p,\ZZ)$ with $\text{coker}(1-\sigma^*)$. Also,
 \[H^0(\Ff_p,\ZZ)\cong \varprojlim(C(X,\ZZ),\sigma^*)\cong \ZZ,\]
 \[ H^1(\Ff_p,\ZZ)\cong \varprojlim{\!}^1(C(X,\ZZ), \sigma^*)(\text{uncountable}),
 \]
where $\sigma^*:C(X,\ZZ)\to C(X,\ZZ)$, $\sigma^*(f)=f\circ
 \sigma$ and $H^n(\Ff_p,\ZZ)=0$ for  $n\ge 2$.
 

We obtain the following exact sequences for $X\subset \Ff_p\subset \Gg_p$
\[0\to \ZZ\to C(X,\ZZ)\to H^1(\Ff_p, X;\ZZ)\to \varprojlim{\!}^1(C(X,\ZZ), \sigma^*)\to 0,\]
\[0\to \ZZ\to C(X,\ZZ)\to H^1(\Gg_p, X;\ZZ)\to \bigoplus_{n=1}^\infty \ZZ\to 0,\]
\[0\to  H^1(\Gg_p, \Ff_p;\ZZ)\to \bigoplus_{n=1}^\infty \ZZ\to
\varprojlim{\!}^1(C(X,\ZZ), \sigma^*)\to\]\[\to H^2(\Gg_p,\Ff_p;\ZZ)\to 0.\]
 
\end{example}

\begin{example}[Subshifts of finite type (SFT)]\label{sft}
    We recall the notion of subshifts of finite type and their groupoids (see
    \cite[Chapter 2]{LM95},\cite[Chapter 2 and Section 5.3]{Mats25}, as well as
    \cite[Example 5.1]{Ma22}). This example extends the preceding Cuntz
    groupoid example. 
    
    Assume that $G=(V,E,t,i)$ is a finite graph,
    where $V$ is the set of vertices (or states), $E$ is the set of edges, $t,i:E\to V$,
    $i(e)$ is the initial state of $e$ and $t(e)$ is the terminal state of $e$
    for all $e\in E$. To simplify the notation we write $V=\{0,1,\dots, N-1\}$,
    where $N$ is the number of vertices. Let $A$ be the adjacency matrix of the
    graph: the $(i,j)$ entry, $A_{ij}$, is 
    the number of edges with initial state $i$ and terminal state $j$. We
    assume that $A$ or, equivalently, $G$ is irreducible: for every $i,j\in V$
    there is $n\ge 1$ such that the $(i,j)$ entry of $A^n$, denoted by
    $(A^n)_{ij}$, is positive. Let $X_A$ be the set of one-sided infinite paths in
    $G$, and let $\sigma_A:X_A\to X_A$ be the shift: $\sigma_A(x_n)_{n\ge
    0}=(x_{n+1})_{n\ge 0}$. Then $X_A$ is a Cantor set and $\sigma_A$ is a
    local homeomorphism on $X_A$. We consider  the corresponding
    Deaconu-Renault groupoid $\Gg_A$:
    \[
        \Gg_A=\{(x,m-n,y)\in X_A\times \ZZ\times X_A\,
        :\,\sigma_A^m(x)=\sigma_A^n(y)\}
    \]
    and the $AF$-subgroupoid
    \[
        \Ff_A=\bigcup_{n=0}^\infty R_A(\sigma_A^n),\,\;\text{where}\; 
        R_A(\sigma_A^n)=\{(x,y)\in X_A\times X_A\,:\,
        \sigma_A^n(x)=\sigma_A^n(y)\}.
    \]
    Since $R_A(\sigma_A^n)$ is equivalent to $X_A$, it follows that $H_0(R_A(\sigma_A^n),\ZZ)\cong C(X_A,\ZZ)$ and 
    \[H_0(\Ff_A,\ZZ)\cong\varinjlim(C(X_A,\ZZ), (\sigma_{A})_*)\cong \varinjlim (\ZZ^N, A^t),\; H_n(\Ff_A,\ZZ)\cong 0\;\text{for}\; n\ge 1.\]
    It is known that
    \[H_0(\Gg_A,\ZZ)\cong\text{coker}(I-A^t),\;\; H_1(\Gg_A,\ZZ)\cong \ker(I-A^t)\;\text{and}\; H_n(\Gg_A,\ZZ)\cong 0\;\text{for}\; n\ge 1.\]
    
    We obtain the following exact sequences for $X_A\subset \Ff_A\subset \Gg_A$
 \[0\to H_1(\Ff_A,X_A;\ZZ)\to C(X_A,\ZZ)\stackrel{h}{\rightarrow} \varinjlim(\ZZ^N, A^t)\to 0,\]
 \[0\to H_1(\Gg_A,X;\ZZ)\to C(X_A,\ZZ)\to \text{coker}(I-A^t)\to 0,\]
 \[0\to H_1(\Gg_A, \Ff_A;\ZZ)\to \varinjlim (\ZZ^N, A^t) \stackrel{q}{\rightarrow} \text{coker}(I-A^t)\to 0,\]
 where $q$ is the quotient map. In particular, $H_1(\Ff_p,X;\ZZ)\cong \ker h$, $H_1(\Gg_p,X;\ZZ)\cong \ker(q\circ h)$ and $H_1(\Gg_A, \Ff_A;\ZZ)\cong (I-A^t)\varinjlim(\ZZ^N, A^t)$.

   For cohomology,
    $H^0(R_A(\sigma_A^n),\ZZ)\cong C(X_A,\ZZ)$ for all $n\ge 0$. Hence
    \[
        H^0(\Ff_A,\ZZ)=\varprojlim(C(X_A,\ZZ),\sigma_A^*),
    \]
 where $\sigma_A^*(f)=f\circ \sigma_A$. To compute the projective limit, we
    recall a few definitions and a proposition from \cite[Section
    4.5]{LM95}. If $i\in V$, the period of $i$ is the greatest common divisor
    of all $n\ge 1$ such that $(A^n)_{ii}>0$. The period $d(A)$ of $A$ is the
    greatest common divisor of the periods of $i$, $i\in V$. The matrix $A$ is
    called aperiodic if $d(A)=1$. For simplicity, we write $d$ for the period of
    $A$. Since $A$ is 
    irreducible there is a partition of $V$ consisting of $d$ sets
    $V_0,\dots,V_{d-1}$ such that every edge that starts in $V_i$ terminates in
    $V_{i+1\,\text{mod }d}$ (Proposition 4.5.6 of \cite{LM95}). Therefore, there
    is a partition $X_0,\dots,X_{d-1}$ of $X_A$, where $X_i=V_iX_A$, such that
    $\sigma_A(X_i)=X_{i+1\,\text{mod }d}$ for all $i=0,\dots,d-1$. It follows
    that $H^0(\Ff_A,\ZZ)\cong \ZZ^d$. Indeed, an element $(a_0,\dots,a_{d-1})\in
    \ZZ^d$ defines $(f_n)\in \varprojlim(C(X_A,\ZZ),\sigma_A^*)$ via
    $f_n|_{X_i}=a_{i-n\,\text{mod }d}$, for all $i=0,\dots,d-1$ and $n\ge 0$. 
    It is clear that these are the only choices. 
    
    We also have
    $H^1(\Ff_A,\ZZ)\cong \varprojlim{\!}^1 (C(X_A,\ZZ),\sigma_A^*)$ and
    $H^n(\Ff_A,\ZZ)=0$ for all $n\ge 2$. 

    It is known that $H^1(\Gg_A,\ZZ)\cong C(X_A,\ZZ)/\langle
    f-f\circ \sigma_A\rangle$ (\cite[Proposition 3.4]{MaMa14}). Using Corollary
    2.3 of \cite{DKM}, we obtain that $H^0(\Gg_A,\ZZ)\cong \ZZ$ and
    $H^n(\Gg_A,\ZZ)=0$ for all $n\ge 2$. Hence, we obtain the following exact
    sequences that are analogous to the ones discussed in Example
    \ref{ex:Cuntz}: 
\[0\to \ZZ^d\to C(X_A,\ZZ)\to H^1(\Ff_A, X_A;\ZZ)\to \varprojlim{\!}^1(C(X_A,\ZZ), \sigma_A^*)\to 0,\]
\[0\to \ZZ\to C(X_A,\ZZ)\to H^1(\Gg_A, X_A;\ZZ)\to C(X_A,\ZZ)/\langle f-f\circ
\sigma_A\rangle \to 0,\]
\[0\to \ZZ\to \ZZ^d\to H^1(\Gg_A, \Ff_A;\ZZ)\to C(X_A,\ZZ)/\langle f-f\circ
    \sigma_A\rangle\to \]\[\to \varprojlim{\!}^1(C(X_A,\ZZ), \sigma_A^*)\to
H^2(\Gg_A,\Ff_A;\ZZ)\to 0.\]
  
In the Appendix, we provide  a description of $H^1(\Gg_A,\ZZ)$ as an inductive limit of
finite groups. 
\end{example}
\begin{example}{\label{trsf}}(Transformation groupoids)

Let $\Gg=\ZZ\ltimes X$ where $X$ is the Cantor set and  $\ZZ \curvearrowright X$ with minimal generator $\varphi\in\text{Homeo}(X)$.

For $y\in X$, let $\Gg_y\subset \Gg$ be the $AF$-subgroupoid obtained by splitting the orbit of $y$. Recall that 
\[\Gg_y=\Gg\setminus\{(m,\varphi^n(y))\mid  (n\le 0\;\text{and}\; m+n>0)\;\text{or}\; (n>0\;\text{and}\;m+n\le 0)\},\]
see for example \cite{DPS}.

It is known  that
\[H_0(\Gg,\ZZ)\cong H_0(\Gg_y,\ZZ)\cong C(X,\ZZ)/\la\; f-f\circ\varphi^{-1}\ra, \]\[H_1(\Gg,\ZZ)\cong \ZZ, \; H_1(\Gg_y,\ZZ)=0\]   and  $H_n(\Gg,\ZZ)=H_n(\Gg_y,\ZZ)=0$ for $ n\ge 2$.
Also,\[H^0(\Gg, \ZZ)\cong H^0(\Gg_y,\ZZ)\cong \ZZ, \; H^1(\Gg, \ZZ)\cong C(X,\ZZ)/\la\; f-f\circ\varphi^{-1}\ra,\] 
\[H^1(\Gg_y,\ZZ)\cong \varprojlim{\!}^1(C(X,\ZZ), \phi_i^*),\] where $\phi_i$ are the embeddings of finite dimensional algebras determined by $\Gg_y$ and \[H^n(\Gg,\ZZ)=H^n(\Gg_y,\ZZ)=0\;\text{for}\; n\ge 2.\]

We get the exact sequences for $X\subset \Gg_y\subset \Gg$

\[0\to H_1(\Gg_y,X;\ZZ)\to C(X,\ZZ)\to C(X,\ZZ)/\la \; f-f\circ\varphi^{-1}\ra \to 0,\]
\[0\to \ZZ\to H_1(\Gg,X;\ZZ)\to C(X,\ZZ)\to C(X,\ZZ)/\la \; f-f\circ\varphi^{-1}\ra \to 0,\]
\[0\to \ZZ\to H_1(\Gg,\Gg_y;\ZZ)\to C(X,\ZZ)/\la \; f-f\circ\varphi^{-1}\ra\to\]\[\to C(X,\ZZ)/\la \; f-f\circ\varphi^{-1}\ra\to 0\]
and
\[0\to \ZZ\to C(X,\ZZ)\to H^1(\Gg_y,X;\ZZ)\to H^1(\Gg_y,\ZZ)\to 0,\]
\[0\to \ZZ\to C(X,\ZZ)\to H^1(\Gg, X;\ZZ)\to C(X,\ZZ)/\la \; f-f\circ\varphi^{-1}\ra\to 0,\]
\[0\to \ZZ\to \ZZ\to H^1(\Gg,\Gg_y;\ZZ)\to C(X,\ZZ)/\la \; f-f\circ\varphi^{-1}\ra\to\]\[\to H^1(\Gg_y,\ZZ)\to H^2(\Gg, \Gg_y;\ZZ)\to 0.\]
Therefore $H_1(\Gg, \Gg_y;\ZZ)\cong\ZZ$ and $H^1(\Gg, \Gg_y;\ZZ)=0$.

For a concrete example, consider the $p$-odometer, $p\ge 2$:
let $X=\{0,1,\dots,p-1\}^\NN$ and  let $\varphi :X\to X$ be addition with $(1, 0,...)$ with carry over to the right. It is
known that $\varphi$ is a minimal homeomorphism (see for example
\cite{Put18}). Let $y=(p-1,p-1,\dots)$. Note that $\varphi(y)=(0,0,\dots)$ and
the forward orbit of $y$ ends with zeros (but the backward orbit ends with
$p-1$'s). It is known that $\Gg_y$ is an AF-groupoid (see \cite{DPS} for
example). In this concrete case, $C^*(\Gg)$ is the Bunce-Deddens algebra and
$C^*(\Gg_y)$ is the $UHF(p^\infty)$ algebra. Indeed, two points $x$ and $y$ are
in the equivalence relation determined by $\Gg_y$ if and only if they are
tail-equivalent: any point in the forward orbit of $y$ ends with $0$, any point
in the backwards orbit of $y$ ends with $p-1$, while if $x$ is not in either of
the forward or backwards orbit of $y$, applying the odometer changes only a
finite number of entries of $x$. Hence
\[
    \Gg_y=\bigcup_{n\ge 0}R(\sigma^n),
\]
where $R(\sigma^n)=\{(x,y)\in X\times X\,:\sigma^n(x)=\sigma^n(y)\}$ and $\sigma$ is the shift
map on $X$. Hence $H_0(\Gg,\ZZ)=H_0(\Gg_y,\ZZ)=\ZZ\left[\frac1{p}\right]$. The homology
sequences become
\[
0\to H_1(\Gg_y,X;\ZZ)\to C(X,\ZZ)\to \ZZ\left[\frac1{p}\right]\to 0    
\]
\[
    0\to \ZZ\to H_1(\Gg,X;\ZZ)\to C(X,\ZZ)\to \ZZ\left[\frac1{p}\right]\to 0
\]
\[
    0\to \ZZ \to \ZZ\to \ZZ\left[\frac1{p}\right]\to \ZZ\left[\frac1{p}\right]\to 0.
\]
For  cohomology, recall from \cite[Example 5.3]{DI} that
$H^0(\Gg_y,\ZZ)=\cong\ZZ$ and $H^1(\Gg_y,\ZZ)=\varprojlim{\!}^1 (C(X,\ZZ),\sigma^*)$.
Since $H^1(\Gg,X;\ZZ)=\text{Hom}(\Gg,\ZZ)$ and $H^1(\Gg,\ZZ)=\ZZ\left[\frac1{p}\right],$
the  exact
sequences for  cohomology become
\[
    0\to \ZZ\to C(X,\ZZ)\to \text{Hom}(\Gg_y,\ZZ)\to \varprojlim{\!}^1
    (C(X,\ZZ),\sigma^*)\to 0,
\]
\[
    0\to \ZZ\to C(X,\ZZ)\to \text{Hom}(\Gg,\ZZ)\to \ZZ\left[\frac{1}{p}\right]\to 0,
\]
\[
    0\to \ZZ\to \ZZ\to 0\to \ZZ\left[\frac{1}{p}\right]\to \varprojlim{\!}^1 (C(X,\ZZ),\sigma^*)\to
    H^2(\Gg,\Gg_y,\ZZ)\to 0. 
\]

\end{example}

\begin{example}
    For a simpler variation of Example \ref{trsf}, assume that $\varphi:X\to
X$ is a minimal homeomorphism of the Cantor set and assume that $m\ge
2$ is such that $\varphi^{m}$ is also
minimal. Let $\Gg=\ZZ\ltimes X$ and let $\Gg^\prime=m\ZZ\ltimes X$. Since both
$\varphi$ and $\varphi^m$ are minimal, $H^0(\Gg,\ZZ)=H^0(\Gg^\prime,\ZZ)=\ZZ$ and
the corresponding map between the two groups is the identity. Also
$H^1(\Gg,\ZZ)\cong C(X,\ZZ)/\langle f-f\circ \varphi^{-1}\rangle$, 
$H^1(\Gg^\prime,\ZZ)\cong C(X,\ZZ)/\langle f-f\circ \varphi^{-m}\rangle$, and                                                                                                                                                                                                                                                                                                        
$H^n(\Gg,\ZZ)=H^n(\Gg^\prime,\ZZ)=0$ for all $n\ge 2$.   We obtain an exact sequence                                                                                                      
\[
\begin{aligned}
0 \longrightarrow \ZZ 
&\xrightarrow{\mathrm{id}} \ZZ
\xrightarrow{\rho^0}
H^1(\Gg,\Gg^\prime;\ZZ)
\xrightarrow{\partial^0}
H^1(\Gg,\ZZ)\xrightarrow{p_1^*} \\
&\xrightarrow{p_1^*}
H^1(\Gg^\prime,\ZZ)
\longrightarrow
H^2(\Gg,\Gg^\prime;\ZZ)
\longrightarrow 0 .
\end{aligned}
\]
Therefore the map $\partial^0:H^1(\Gg,\Gg^\prime;\ZZ)\to H^1(\Gg,\ZZ)$ is
injective and $H^1(\Gg,\Gg^\prime;\ZZ)$ can be identified with
the kernel of the map $p_1^*$ from 
$C(X,\ZZ)/\langle f-f\circ \varphi^{-1}\rangle$ to $C(X,\ZZ)/\langle f-f\circ
\varphi^{-m}\rangle$. 
To understand this map we use the continuous cocycle picture for $H^1(\Gg,\ZZ)$
and, respectively, $H^1(\Gg^\prime,\ZZ)$. Specifically, if $f\in C(X,\ZZ)$,
then $c_f:\Gg\to \ZZ$,
\[
    c_f(k,x):=\begin{cases}
        \sum_{j=0}^{k-1}f\circ \varphi^{-j}(x) & \text{ if  }k\ge 1\\
        0 & \text{ if  }k=0\\
        -\sum_{j=1}^{-k} f\circ \varphi^{j}(x) & \text{ if  }k<0
    \end{cases}
\]
is a $1$-cocycle. Conversely, if $c:\Gg\to \ZZ$ is a 1-cocycle, then  $f_c(x):=c(1,x)$ defines an
element in $C(X,\ZZ)$. Note that $c$ is a 1-coboundary if and only if there is
$h\in C(X,\ZZ)$ such that $c(1,x)=h(x)-h\circ \varphi^{-1}(x)$. Hence
$[c]\mapsto [f_c]$ is an isomorphism from $H^1(\Gg,\ZZ)$ to $C(X,\ZZ)/\langle f-f\circ \varphi^{-1}\rangle$.
Since $c_f(m,x)=f(x)+f\circ \varphi^{-1}(x)+\dots+f\circ \varphi^{-(m-1)}(x)$, it follows that
$H^1(\Gg,\Gg^\prime;\ZZ)$ can be identified with the kernel of the map $p_1^*$
from $C(X,\ZZ)/\langle f-f\circ \varphi^{-1}\rangle$ to $C(X,\ZZ)/\langle
f-f\circ \varphi^{-m}\rangle$ given by
\[
[f]\mapsto [x\to f(x)+f\circ\varphi^{-1}(x)+\cdots +f\circ \varphi^{-(m-1)}(x)].
\]
 Moreover, $H^2(\Gg,\Gg^\prime;\ZZ)$ can be identified with the cokernel of $p_1^*$.
\end{example}
\begin{example}
   Continuing the set up of Example \ref{trsf}, assume now that $(X,\varphi)$
   is minimal and $m\ge 2$ is such that $\varphi^m$ is not minimal. For
example, if $\varphi$ is the 2-odometer, then any even power of $\varphi$ is
not a minimal homeomorphism. According to Theorem 3.1 of \cite{Ye92} there is a divisor
$k=k(m)$ of $m$ and a clopen partition
\[
X=X_0\sqcup X_1\sqcup\cdots\sqcup X_{k-1}
\]
such that $\varphi(X_i)=X_{i+1\; (\bmod k)}$ and
$\varphi^m|_{X_i}$ is minimal for each $i\in \{0,1,\dots,k-1\}$. Hence
$H^0(\Gg^\prime,\ZZ)$ can be identified with $\ZZ^k$ and the map from
$H^0(\Gg,\ZZ)\cong \ZZ$ to $H^0(\Gg^\prime,\ZZ)$ is given by $a\mapsto
(a,\dots,a)$. The groups $H^1(\Gg,\ZZ)$ and $H^1(\Gg^\prime,\ZZ)$ have the same
characterization as above. Using the relative cocycle picture of
$H^1(\Gg,\Gg^\prime;\ZZ)$, the map $\rho^0:H^0(\Gg^\prime,\ZZ)\to
H^1(\Gg,\Gg^\prime;\ZZ)$ from the long exact sequence is defined by 
\[
    \rho^0(a_0,\dots,a_{k-1})(1,x)=a_i-a_{(i-1) \bmod k}\,\,\text{ if  }\,x\in
    X_i.
\]
Also, the map from $H^1(\Gg,\Gg^\prime;\ZZ)$ to $H^1(\Gg,\ZZ)$ is given by
$[c]\mapsto [c]_{\Gg}$, where $c:\Gg\to \ZZ$ is a relative one-cocycle, i.e.
$c|_{\Gg^\prime}=0$, and $[c]_{\Gg}$ is the class of $c$ in $H^1(\Gg,\ZZ)$. The
map $p_1^*:H^1(\Gg,\ZZ)\to H^1(\Gg^\prime,\ZZ)$ has the same description as
above.
\end{example}
\bigskip

\section{Appendix}
\bigskip
\subsection{Co-effaceable functors and projective modules}
Recall that a functor $F$ from the category of $\Gg$-modules to the category of Abelian groups is co-effaceable if any module $M$ can be embedded in a module $\bar M$ such that $F(\bar M)=0$, see \cite{Br}, page 73. 
\begin{prop}\label{prop:coeffac_1}
  Assume that $\Gg$ is an ample groupoid with a $\sigma$-compact unit space. Then
$H^{*}(\Gg,-)$ is co-effaceable in positive degrees.
\end{prop}
\begin{proof}
  Let $n\ge 1$, let $M$ be a $\Gg$-module and let
  $M^{*}:=\text{Coind}_{{\go}}^{\Gg}M$, the co-induction  to $\Gg$ of the
  restriction of $M$ to $\go$. Recall that there is a map
  $\gamma:M\to M^{*}$ defined via $\gamma(m)(f)=fm$. We note
  that $\gamma$ is injective when one co-induces from the subgroupoid
  $\go$. Indeed, assume that $\gamma(m)=0$ for some $m\in
  M$. Let $e\in \ZZ[\Gg]$ be a local unit such that $em=m$. It
  follows that $m=\gamma(m)(e)=0$. Thus $\gamma$ is
  injective. Moreover, by  Shapiro's lemma, \ref{lem:Shapiro},
  $H^{n}(\Gg,M^{*})\cong H^{n}(\go,M)$. However, $H^{n}(\go,M)=0$
  for all $n\ge 1$ (see the proof of Corollary \ref{cor:H2G0}). So every module
  $M$ embeds into a module $M^{*}$ whose cohomology groups vanish
  in positive degrees. Thus
  $H^{*}(\Gg,-)$ is co-effaceable in positive degrees. 
\end{proof}

Next we consider the functor $H^*(\Gg,\Gg^\prime;-)$, where $\Gg^\prime$ is a
clopen subgroupoid of $\Gg$ such that $\go=\Gg^{\prime(0)}$. Moreover, we
assume that $\ZZ[\Gg]$ is projective over $\ZZ[\Gg^\prime]$. 
The following lemma provides sufficient hypotheses under which the
projective condition is satisfied. It extends Lemma 2.13 of \cite{BDGW} to the case of
clopen subgroupoids. The proof  follows very closely the proof from \cite{BDGW}.
\begin{lem}\label{lem:projective}
  Let $\Gg^{\prime}$ be a clopen subgroupoid of an ample groupoid
  $\Gg$. Let $X:=\Gg^{\prime}\backslash\Gg$ be the quotient
  space of left cosets. Assume that $X$ is $\sigma$-compact. Then
  $\ZZ[\Gg]$ is a projective module over $\ZZ[\Gg^{\prime}]$.
\end{lem}
\begin{proof}
  Since $\Gg^{\prime}$ is clopen, it follows that $X$ is
  Hausdorff. If $U\subset \Gg$ is a compact open bisection, then
  $q|_{U}:U\to q(U)$, where $q:\Gg\to X$ is the quotient map, is a
  homeomorphism onto a compact open subset of $X$. Since $X$ is
  $\sigma$-compact, there is a covering of $X=\bigsqcup_{i\in I}q(U_i)$. Since
$q^{-1}(q(U_i))=\Gg^\prime U_i$, it follows that $\Gg=\bigsqcup_{{i\in
I}}\Gg^\prime  U_{i}$. Then, as in the proof
of \cite[Lemma 2.13]{BDGW}, as a $\ZZ[\Gg^{\prime}]$-module,
  \[
    \ZZ[\Gg]\cong \oplus_{{i\in I}}\ZZ[\Gg^{\prime}]\chi_{U_{i}}.
  \]
  Using Remark 2.9 of \cite{BDGW}, we conclude that $\ZZ[\Gg]$ is projective
  as a $\ZZ[\Gg^{\prime}]$-module. 
\end{proof}
\begin{rmk}\label{n-proj} Note that if $\Gg$ is $\sigma$-compact, then
  $X=\Gg^{\prime}\backslash\Gg$ is also $\sigma$-compact. A similar argument shows that, under the same assumptions, $\ZZ[\Gg^{(n)}]$ is projective as a $\ZZ[\Gg^{\prime}]$-module, see also Corollary 2.14 in \cite{BDGW}. 
  
\end{rmk}

Next we prove the second step needed to show that the functor
$H^*(\Gg,\Gg^\prime;-)$ is cohomological, the  first step being Lemma \ref{es2}.
\begin{prop}\label{prop:L_exact}
    The functor that takes a
$\Gg$-module $M$ to the module $L(M)$ defined in \eqref{eq:main_SES} is exact.
\end{prop}
\begin{proof}
    Since $\ZZ[\Gg]$ is projective over $\ZZ[\Gg^\prime]$, the functor
$\text{Hom}_{\Gg^\prime}(\ZZ[\Gg],-)$ is exact (see, for example, \cite[Chapter
I, Section 7, p.~21]{Br}). It follows that the functor
$\ZZ[\Gg]\text{Hom}_{\Gg^{\prime}}(\ZZ[\Gg],-)$ is exact. Moreover, the map $\gamma_M:M\to M^*$,
$\gamma_M(m)(f)=fm$ is natural: if $\varphi:M\to N$ is a
$\ZZ[\Gg]$-module morphism, then it is easy to see that $\varphi^*\circ
\gamma_M=\gamma_N\circ \varphi$, where $\varphi^*:M^*\to N^*$ is defined by
$\varphi^*(f)=\varphi\circ f$. Indeed
\[
    \varphi^*\circ \gamma_M(m)(f)=\varphi(\gamma_M(m)(f))=\varphi(fm)=f\varphi(m)
    =\gamma_N(\varphi(m))(f).
\]
An application of the snake lemma implies the conclusion.
\end{proof}
We prove the last property of $H^*(\Gg,\Gg^\prime;-)$ that is needed in
the proof of Theorem \ref{thm:cont_cocycle}.
\begin{prop}
    \label{prop:coeffac_2}
Assume that $\Gg^\prime$ is a clopen subgroupoid of $\Gg$ such that
$\ZZ[\Gg]$ is projective over $\ZZ[\Gg^\prime]$. Then $H^n(\Gg,\Gg^\prime;-)$ is
co-effaceable for $n\ge 2$.
\end{prop}
\begin{proof}
 Let $M$ be a $\Gg$-module. Since the category of $\Gg$-modules has enough
injectives (see \cite[Corollary 1.6]{K88} combined with Steinberg's
equivalence between $\Gg$-sheaves and $\Gg$-modules), there is an injective
module $I$ such that $M\hookrightarrow I$. Proposition \ref{prop:coeffac_1}
implies that $H^n(\Gg,I)=0$ for all $n\ge 1$. Since the restriction of $I$ to
$\Gg^\prime$ is injective (see \cite[Definition 2.17 and Proposition 2.18]{M25}),
$H^n(\Gg^\prime,I)=0$ for all $n\ge 1$. The long exact sequence of Theorem
\ref{cor:LExS} implies that $H^n(\Gg,\Gg^\prime;I)=0$ for all $n\ge 2$. The
conclusion follows.
\end{proof}
\subsection{First order cohomology for subshifts of finite type}
Given a subshift of finite type as in Example \ref{sft}, we describe
$H^1(\Gg_A,\ZZ)$ as an inductive limit of finite groups. We specialize to the
Cuntz groupoid  $\Gg_p$, and prove that its first $\ZZ$-valued
cohomology is independent of $p$.

We continue with the notation from Example
\ref{sft}. Let $C_n$ be the subset of $C(X_A,\ZZ)$ consisting of the functions
that depend on the first $n$ variables. That is, $C_n$ is the span of
$\chi_{Z(\alpha)}$, where $\alpha\in E^n$ -- the set of paths of length $n$. If
$i_n:C_n\to C_{n+1}$ is the inclusion, then $C(X_A,\ZZ)=\varinjlim (C_n,i_n)$.
Let $D_n:=(I-\sigma_A^*)|_{C_n}$. Then $D_n:C_n\to C_{n+1}$ is given by the
formula
\[
    D_n(f)(x_0,\dots,x_n)=f(x_0,\dots,x_{n-1})-f(x_1,\dots,x_n).
\]
For a matricial perspective of $D_n$, we can consider the graph $F_n$ whose
vertices consist of $E^n$, the paths of length $n$, and edges being $E^{n+1}$, the paths
of length $n+1$. If $\alpha\in E^{n+1}$, $\alpha=\alpha_0\dots
\alpha_n$, then $t(\alpha)=\alpha_0\dots \alpha_{n-1}$ and
$i(\alpha)=\alpha_1\dots\alpha_{n}$. Let $M_n$ be the incidence matrix of the graph $F_n$, i.e. the $(i,j)$ entry of $M_n$
equals $1$ if $t(e_j)=v_i$ and $-1$ if $i(e_j)=v_i$.
Recall that the number of rows in $M_n$ equals the number of vertices in $F_n$, that is, the
cardinality of $E^n$, $\vert E^n\vert$, and the number of columns in $M_n$ equals the
number of edges in $F_n$, $\vert E^{n+1}\vert$.  Since $C_n$ can be
identified with $\ZZ^{\vert E^n\vert}$, the operator $D_n$ is given via 
\[
    D_n(f)=M_n^tf\,\text{ for all }f\in C_n\cong \ZZ^{\vert E^n\vert}.
\]
It is easy to check that $i_{n+1}\circ D_n=D_{n+1}\circ i_n$. Hence we obtain
well defined maps $J_n:C_n/(D_{n-1}(C_{n-1}))\to C_{n+1}/(D_n(C_n))$ defined via
$J_n[f]=[i_n(f)]$ for all $n\ge 0$. It follows that
\[
    C(X_A,\ZZ)/\langle f-f\circ \sigma_A\rangle\cong \varinjlim
    (C_n/D_{n-1}(C_{n-1}),J_n). 
\]

For the particular case of the Cuntz groupoid, we have $\vert E^n\vert=p^n$ and the
graph $F_n$ defined above is called the order $n$ de Brujin graph (see, for
example \cite[page 1007]{BP07}). Since $F_n$ is connected, the rank of the
incidence matrix $M_n$ equals $p^n-1$ (\cite[Theorem 8.3.1]{GR01}).
Since the Smith normal form of an incidence matrix has the form $\displaystyle
\begin{bmatrix} I & 0 \\ 0 & 0\end{bmatrix}$ (see, for example, \cite[Theorem
2.13]{Bapat10}),  $C_n/D_{n-1}(C_{n-1}))\cong \ZZ^{p^n-p^{n-1}+1}$
(\cite[Theorem 12.9 and Theorem 12.21]{DF04}). Hence
\begin{equation}\label{eq:H1_Gp}
    H^1(\Gg_p,\ZZ)\cong \varinjlim (\ZZ^{p^n-p^{n-1}+1},J_n).
\end{equation}

\begin{thm}\label{thm_H1Gp}
    Let $\Gg_p$ be the Cuntz groupoid defined using $X=\{1,\dots,p\}^{\NN}$, $p\ge 2$,
and $\sigma:X\to X$ the unilateral shift. Then
\[
    H^1(\Gg_p,\ZZ)\cong \bigoplus_{n=1}^\infty \ZZ.
\]
\end{thm}
\begin{proof}
    We prove, by induction, that one can chose bases in $\ZZ^{p^n-p^{n-1}+1}$
such that with respect to these bases $J_n$ is the inclusion map for all $n\ge
1$. Since $E^0$ consists of one vertex, $C_0\cong \ZZ$. Then $D_0:C_0\to C_1$ is
the 0 map since
\[
    D_0(k)(x_0,x_1)=k-k=0.
\]
Hence $C_1/D_0(C_0)\cong C_1\cong \ZZ^p$. 

A basis for $C_1$ consists of the
characteristic functions of cylinders $Z(e)$ with $e\in E^1$. For simplicity,
we write $\chi_{\alpha}$ instead of $\chi_{Z(\alpha)}$ for the characteristic function of
the cylinder $Z(\alpha)$ for $\alpha\in E^n$ and $n\ge 1$. By definition
\[
    D_1(\chi_e)=\sum_{f\in E^1} \bigl(\chi_{ef}-\chi_{fe}\bigr).
\]
Let $\eta_e:=D_1(\chi_e)$ for all $e\in E^1$. Then $D_1(C_1)$ is spanned by
$\{\eta_e\}_{e\in E^1}$. Moreover
\[
    \sum_{e\in E^1}\eta_e=\sum_{e,f\in E^1}\bigl(\chi_{ef}-\chi_{fe}\bigr)=0.
\]
Using that $E^1=\{1,2,\dots,p\}$, we claim that $\{\eta_i\}_{i=1}^{p-1}$ are
linearly independent and, thus form a basis for $D_1(C_1)$. Indeed, assume that 
\[
    \sum_{i=1}^{p-1} a_i\eta_i=\sum_{i=1}^{p-1} a_i\sum_{j=1}^p \bigl(\chi_{ij}-\chi_{ji}\bigr)=0.
\]
Let $k\in \{1,\dots,p-1\}$.  Then
\[
   \left( \sum_{i=1}^{p-1}a_i\eta_i\right)(k,p)=a_{k}.
\]
Hence $a_k=0$ for all $k=1,\dots, p-1$. Therefore $\{\eta_i\}_{i=1}^{p-1}$ is a   
basis for $D_1(C_1)$ and, hence, $D_1(C_1)$ has dimension $p-1$. 
Moreover, since 
\[
    \chi_{ip}=\eta_i+\sum_{j=1}^{p-1}\bigl(\chi_{ji}-\chi_{ij}\bigr)+\chi_{pi}
\]
for all $i=1,\dots, p-1$, we can replace the basis $\{\chi_{ij}\}_{i,j=1}^p$ of
$C_2$ with the basis
\[
    \{\eta_i\}_{i=1}^{p-1}\bigcup \{\chi_{ij}\,:(i,j)\ne (1,p),\dots, (p-1,p)\}.
\] Therefore 
\[
   \Bb_2:=\{[\chi_{ij}]\,:\,(i,j)\ne (1,p),\dots,(p-1,p)\} 
\] 
is a basis for $C_2/D_1(C_1)$. Hence the dimension of $C_2/D_1(C_1)$ equals
$p^2-p+1$.  

Recall that $J_1[f]=[i_1(f)]$, where $i_1:C_1\to C_{2}$ is the inclusion map.
If $f=\chi_i$, $i=1,\dots,p$, then
\[
    i_1(\chi_i)=\sum_{j=1}^p \chi_{ij}.
\]
Using the fact that in $C_2/D_1(C_1)$, $\left[\sum_{j=1}^p (\chi_{ij}-\chi_{ji})\right]=0$
for all $i=1,\dots,p$, we obtain that
\[
    J_1[\chi_i]=\sum_{j=1}^p [\chi_{ij}]=\sum_{j=1}^p [\chi_{ji}]\,\text{ for
    all  }\, i=1,\dots,p.
\]
Set $\zeta_i:=J_1[\chi_i]$, $i=1,\dots, p$ and, for convenience,
$\xi_{ij}:=[\chi_{ij}]$, $(i,j)\ne (1,p),\dots, (p-1,p)$. We claim that
\[
    \Bb_2^\prime:=\{\zeta_i\}_{i=1}^p\bigcup \{\xi_{ij}\,:1\le i,j\le p-1\}
\]
is also a basis for $C_2/D_1(C_1)$. Note that we replaced $\xi_{p1},\xi_{p2},\dots,
\xi_{pp}$ with $\zeta_1,\dots,\zeta_p$. Since $\Bb_2^\prime$ and $\Bb_2$ have the same cardinality, it
suffices to prove that $\xi_{pi}$ is a linear combination of elements of
$\Bb_2^\prime$ for all $i=1,\dots, p$. Assume that $1\le i< p$. Then, since
$\zeta_i=\sum_{j=1}^{p} \xi_{ji} $, it follows that
\begin{equation}\label{eq:x_pi}
\xi_{pi}=\zeta_i-\sum_{j=1}^{p-1}\xi_{ji}.
\end{equation}If $i=p$, we use the fact that
$\zeta_p=\sum_{j=1}^p \xi_{pj}$ and, thus, $\xi_{pp}=\zeta_p-\sum_{i=1}^{p-1}\xi_{pi}$. Using
\eqref{eq:x_pi}, we obtain that
\[
    \xi_{pp}=\zeta_p-\sum_{i=1}^{p-1}\sum_{j=1}^{p-1} (\zeta_i-\xi_{ji}).
\]
Therefore, every element in $\Bb_2$ is a linear combination of elements in
$\Bb_2^\prime$ and, thus, $\Bb_2^\prime$ is a basis for $C_2/D_1(C_1)$. With
respect to the basis $\{[\chi_{i}]\}_{i=1}^p=\{\chi_i\}_{i=1}^p$ for $C_1\simeq
C_1/D_0(C_0) $ and the basis $\Bb_2^\prime$ for $C_2/D_1(C_1)$, the map $J_1$
has the matrix representation
\[
    J_1=\begin{bmatrix} I_p \\ O_{(p-1)^2\times p}\end{bmatrix}.
\] 
Hence $J_1:\ZZ^p\to \ZZ^{p^2-p+1}$ is the inclusion map.

Inductively, define 
\[
    \Bb_{n+1}^\prime:=J_n(\Bb_n^\prime)\bigcup \{[\chi_{i\omega
    j}]\,:\,i,j=1,\dots,p-1,\omega\in E^{n-1} \}
\]
for all $n\ge 2$. Then a computation similar to the one above shows that
$\Bb_n^\prime$ is a basis for all $n\ge 1$. With respect to the basis
$\Bb_n^\prime$ and $\Bb_{n+1}^\prime$, the map $J_n$ is the inclusion. This implies the
conclusion.
\end{proof}

\end{document}